\documentclass[11pt]{article}
\usepackage[T1]{fontenc}
\usepackage{lmodern}
\usepackage[margin=1in]{geometry}
\usepackage{amsmath,amssymb,amsthm,mathtools}
\usepackage{microtype}
\usepackage{enumitem}
\usepackage{xcolor}
\usepackage[colorlinks=true,linkcolor=blue!45!black,citecolor=blue!45!black,urlcolor=blue!45!black]{hyperref}
\usepackage{bookmark}
\setlist[enumerate]{itemsep=3pt,topsep=5pt}
\newtheorem{theorem}{Theorem}[section]
\newtheorem{proposition}[theorem]{Proposition}
\newtheorem{lemma}[theorem]{Lemma}
\newtheorem{corollary}[theorem]{Corollary}
\newtheorem{example}[theorem]{Example}
\theoremstyle{definition}
\newtheorem{definition}[theorem]{Definition}
\theoremstyle{remark}
\newtheorem{remark}[theorem]{Remark}
\numberwithin{equation}{section}
\newcommand{\C}{\mathbb C}
\newcommand{\D}{\mathbb D}
\newcommand{\OO}{\mathcal O}
\newcommand{\CC}{\mathcal C}
\newcommand{\AP}{\mathcal A}
\newcommand{\PP}{\mathcal P}
\newcommand{\supp}{\operatorname{supp}}
\newcommand{\bpe}{\operatorname{bpe}}
\newcommand{\abpe}{\operatorname{abpe}}

\newcommand{\TV}[1]{\lVert #1\rVert_{\mathrm{TV}}}
\newcommand{\norm}[1]{\lVert #1\rVert}

\newcommand{\dd}{\,d}
\title{Approximation in the mean and bounded point evaluations\\
on reduced Stein curves}
\author{Mihai Putinar\\[0.4em]
  \small Department of Mathematics, University of California, Santa Barbara\\
  \small Santa Barbara, CA 93106-3080, USA\\
  \small\href{mailto:mputinar@math.ucsb.edu}{\texttt{mputinar@math.ucsb.edu}}}
\date{5 December 2026}
\hypersetup{
  pdftitle={Approximation in the mean and bounded point evaluations on reduced Stein curves},
  pdfauthor={Mihai Putinar}
}

\begin{document}
\maketitle
\vspace{-1.5em}
\begin{abstract}
Let \(M\) be an open Riemann surface and let \(\mu\) be a finite positive
measure with compact support in \(M\). For every \(1\leq p<\infty\),
the analytic functions on \(M\) fail to be dense in \(L^p(\mu)\) if and
only if they admit a nonempty open set of analytic bounded point
evaluations. The proof combines the planar analytic-capacity estimates
of Aleman--Richter--Sundberg and Tolsa with a global Cauchy kernel of
Scheinberg-Forstneri\v{c} type on the surface. Analytic normalization and a global
conductor transfer the result to reduced Stein curves, allowing
infinitely many singular points and atomic measures; on a closed
analytic curve in \(\C^N\) the same dichotomy holds for restrictions
of polynomials and of entire functions. Explicit kernels on elliptic
and transcendental curves, a Swiss-cheese example for unrestricted
rational approximation, and a comparison with moment problems on
non-compact one-dimensional supports delimit the hypotheses.
\end{abstract}

\section*{Introduction}
\addcontentsline{toc}{section}{Introduction}

One of the most important results of the last decade of the twentieth
century in operator theory and function theory of a complex variable
is J.~E.~Thomson's theorem \cite{Thomson}. Given a finite positive Borel
measure with compact support in the complex plane, his result
characterizes failure of density of complex polynomials in \(L^p(\mu)\),
\(1\leq p<\infty\), in terms of the existence of analytic bounded point
evaluations. In its sharp form, the theorem provides in addition a
decomposition of the closure of the polynomials into a full \(L^p\)
summand and summands carrying analytic bounded point evaluations; only
the existence dichotomy is generalized in the present paper. While Thomson's
motivation was rooted in his studies, partly in collaboration with Olin
\cite{OlinThomson}, of the fine structure of subnormal operators
\cite{Conway}, his theorem
also reaches into potential theory and geometric function theory.
Density of complex polynomials in Lebesgue spaces has a long and
fascinating history, already for measures supported by the unit circle.

The unit circle already provides a precise classical model for this
phenomenon. Let \(m=d\theta/(2\pi)\) be normalized arc length on
\(\mathbb T=\partial\D\), and write the Lebesgue decomposition of a
finite positive measure as \(d\mu=w\,dm+d\mu_s\), with \(\mu_s\perp m\).
The Szeg\H{o} extremal formula and the Kolmogorov--Krein completeness
criterion \cite{Szego1920,Kolmogorov1941,Krein1945} give
\[
\inf\left\{\int_{\mathbb T}|P|^2\dd\mu:
 P\in\C[z],\ P(0)=1\right\}
 =\exp\!\left(\int_{\mathbb T}\log w\dd m\right),
\qquad e^{-\infty}=0,
\]
and, consequently,
\[
\overline{\C[z]}^{\,L^2(\mu)}=L^2(\mu)
\quad\Longleftrightarrow\quad
\int_{\mathbb T}\log w\dd m=-\infty.
\]
See also \cite[Addenda B]{Achiezer} and
\cite[Theorem 2.2, pp.~435--436, and Theorem 8.1,
pp.~449--450]{SimonOPUC2005}. The singular part does not affect this
criterion. In particular, analytic polynomials are dense for every
finite positive singular measure on the circle. This last assertion
also follows directly from the F.~and M.~Riesz theorem
\cite{RieszRiesz1916}: an annihilating measure \(g\mu\), with \(g\in L^2(\mu)\),
would be both singular and absolutely continuous with respect to
\(m\), and hence zero.

When \(\int\log w\dd m>-\infty\), let \(D_w\) be the Szeg\H{o}
outer function, normalized by \(D_w(0)>0\), with
\(|D_w|^2=w\) almost everywhere on \(\mathbb T\).
The Hardy-space evaluation estimate applied to \(PD_w\) yields
\[
|P(a)|\leq
\frac{\|P\|_{L^2(\mu)}}{|D_w(a)|\sqrt{1-|a|^2}},
\qquad a\in\D,\quad P\in\C[z].
\]
Since \(D_w\) is analytic and nonvanishing, these bounds are uniform
on compact subsets of \(\D\). Thus failure of density in the circle
case produces analytic bounded point evaluations throughout the disk,
with an explicit bound; see \cite[(8.10)--(8.11), p.~450]{SimonOPUC2005}.

The original proof of Thomson's theorem was simplified in stages.
Brennan's account \cite{Brennan2006} and the capacity formulation of
Aleman--Richter--Sundberg \cite{ARS} expose the local Cauchy-transform
mechanism behind the existence assertion. Biswas and Putinar
\cite{BiswasPutinar} established a Thomson-type approximation theorem
on rational algebraic curves and asked, in
\cite[Section 4.2]{BiswasPutinar}, for an intrinsic analogue on open
Riemann surfaces. The compact-support case of that question is answered
here without any genus restriction, and
Section~\ref{sec:affine-transfer} extends the rational-curve setting of
\cite{BiswasPutinar} to arbitrary reduced Stein curves.

The passage to singular curves takes place in the analytic space category, modeled by the theory of schemes in algebraic geometry.
Basic references to analytic spaces are \cite{Narasimhan1966, GrauertRemmert, GrauertRemmert-Stein}.
For a reduced Stein curve, the normalization can have countably many
components and the singular set can be infinite. A global analytic
conductor is constructed by prescribing sufficiently high zero orders
on the normalization. Properness and compact support make the exceptional
set relevant to the measure finite. This proves the density--evaluation
equivalence on reduced Stein curves. The Cartan extension theorem and
Taylor approximation then identify the intrinsic analytic space with
the closures of both entire and polynomial restrictions on a closed
analytic curve in \(\C^N\).

The essential global tool is a Cauchy kernel with a single diagonal
pole on \(M\times M\). Such kernels are classical on open Riemann
surfaces: they belong to the Behnke--Stein circle of ideas
\cite{BehnkeStein}, they are used by Scheinberg
\cite[Lemma 2.1 and Section 7]{Scheinberg} in uniform approximation,
and Forstneri\v{c} \cite[Section 3]{Forstneric} gives a recent
parametric construction. Lemma~\ref{lem:kernel} below contains a short
construction based on Cartan's Theorem B. The kernel has the two
properties the planar method needs: its single diagonal pole gives an
exact annihilator identity, while its analytic remainder admits uniform
bounds when the source variable stays in a compact set. These two
properties allow the planar capacity estimates to be used in one
coordinate disk.

The global framework of Stein spaces, including Cartan's Theorems
A and B and their extension consequences, is developed in
Grauert--Remmert \cite[Chapters IV--V]{GrauertRemmert-Stein}.
For the analytic geometry at singular points, we use the classical
framework of Narasimhan's lecture notes \cite[Chapters IV and VI]{Narasimhan1966}.
The local universal-denominator argument and the normalization theorem
provide the analytic foundation for the conductor and finite-jet
arguments below. Steinness of the normalization is treated in
\cite{Narasimhan1962}, and the prescribed-divisor construction uses the
Weierstrass theorem \cite[Theorem 26.5]{Forster1981}. The distinction
between local analytic normalization and global function rings is
explained for instance in \cite{AcquistapaceBrogliaFernando}.

The use of analytic functions on a Stein space also connects the present
approach with the functional calculus for representations of algebras
of global analytic sections \cite{Putinar1980}. For the topology on
modules of analytic sections and character theory of Stein algebras,
see \cite[Chapter V, Sections 6--7, pp.~163--185]{GrauertRemmert-Stein}.

The present article has seven parts. Section~\ref{sec:planar} states the two
planar estimates with exact references and proves the needed capacity
continuity. Section~\ref{sec:kernel} constructs the kernel and proves
its compact-set bounds. Section~\ref{sec:intrinsic} establishes the
intrinsic existence theorem and identifies the bounded evaluations
under density. Section~\ref{sec:affine-transfer} proves the transfer to
reduced Stein curves and the polynomial and entire-function corollaries
for closed analytic curves, with algebraic and infinitely nodal examples.
Section~\ref{sec:elliptic} contains the explicit elliptic calculation
and its extension to transcendental curves \(w^2=\varphi(z)\), including
\(w^2=\sin z\). Section~\ref{sec:fixed-domain}
explains the fixed-domain hypothesis, gives a Swiss-cheese
counterexample for unrestricted rational approximation, and relates it
to the structure theory of \(R^p(K,\mu)\) in the plane.
Section~\ref{sec:real-line} drops compact support while staying on
one-dimensional supports: it compares the preceding theorems with
Riesz's moment-indeterminacy criterion, with the polynomial-density
results of Berg and Christensen on the real line, and with the recent
theory of bounded point evaluations on real algebraic curves developed
by Kimsey and the author, and it isolates the resulting departures
from the Thomson-type dichotomy. A short closing section collects
open problems.
The conclusion is the existence part of a Thomson-type theorem; no
irreducible decomposition of the completed space is asserted.

Throughout, an open Riemann surface is connected, noncompact,
second-countable, and without boundary. Disjoint unions of such surfaces
are allowed explicitly when discussing normalization. We write
\(\OO(M)\) for the analytic functions on a surface or such a union.

\section{Local planar estimates}\label{sec:planar}

We use unnormalized planar area \(dA=dx \wedge dy\). For a compact set
\(F\subset\C\), its analytic capacity is
\[
\gamma(F)=\sup\left\{
\left|\lim_{z\to\infty}z\,u(z)\right|:
u\in H^\infty(\widehat{\C}\setminus F),\
u(\infty)=0,\ \norm{u}_\infty\leq1
\right\}.
\]
For a general set \(E\subset\C\), set
\[
\gamma(E)=\sup\{\gamma(F):F\subset E,\ F\text{ compact}\}.
\]
We shall use monotonicity and
\(\gamma(a+rE)=r\gamma(E)\), \(a\in\C\), \(r>0\).

\subsection{The Aleman--Richter--Sundberg norming inequality}
There are absolute constants \(\varepsilon_0>0\) and \(C_0<\infty\)
such that, for any Borel set \(E\subset\overline\D\) with
\(\gamma(E)<\varepsilon_0\),
\begin{equation}\label{eq:ARS}
|P(0)|\leq \frac{C_0}{\pi}
\int_{\overline\D\setminus E}|P(z)|\dd A(z),
\qquad P\in\C[z].
\end{equation}
This is a normalization of Lemma B, p.~458, of Aleman--Richter--Sundberg
\cite{ARS}; the same formulation is recorded in \cite[Lemmas 2--3]{Yang}.
The inequality encodes deep planar capacity theory.

\begin{lemma}[Uniform local norming]\label{lem:norming}
Let \(r>0\), \(a\in\C\), and let \(E\subset\overline{B(a,r)}\) be a Borel set.
If
\[
\gamma(E)<\frac{\varepsilon_0r}{2},
\]
then every \(F\) analytic on a neighborhood of
\(\overline{B(a,r)}\) satisfies
\begin{equation}\label{eq:half-disk}
\sup_{b\in B(a,r/2)}|F(b)|
\leq \frac{4C_0}{\pi r^2}
\int_{B(a,r)\setminus E}|F(z)|\dd A(z).
\end{equation}
\end{lemma}

\begin{proof}
First, \eqref{eq:ARS} extends from polynomials to functions analytic
near \(\overline\D\), by uniform convergence of their Taylor polynomials
on \(\overline\D\).

If \eqref{eq:ARS} is available only for compact exceptional sets, the
Borel case follows by approximation from inside: choose compact
\(E_n\subset E\) with \(A(E\setminus E_n)\to0\); then
\(\gamma(E_n)\leq\gamma(E)\), and the area integrals over
\(\overline\D\setminus E_n\) converge to the one over
\(\overline\D\setminus E\), so the same constant serves for \(E\).

Now fix \(b\in B(a,r/2)\). The disk
\(\overline{B(b,r/2)}\) lies in \(B(a,r)\). Under the map
\(z=b+(r/2)\zeta\), the exceptional set
\[
E_b=\frac{2}{r}\bigl((E\cap\overline{B(b,r/2)})-b\bigr)
\subset\overline\D
\]
has capacity less than \(\varepsilon_0\).
Apply the analytic version of \eqref{eq:ARS} to
\(F(b+(r/2)\zeta)\), and change variables:
\[
|F(b)|\leq \frac{4C_0}{\pi r^2}
\int_{B(b,r/2)\setminus E}|F|\dd A
\leq \frac{4C_0}{\pi r^2}
\int_{B(a,r)\setminus E}|F|\dd A.
\]
The right-hand side does not depend on \(b\), giving the assertion.
\end{proof}

For a finite compactly supported complex measure \(\sigma\) on \(\C\),
write
\begin{align}
\CC_\epsilon\sigma(z)
&=\int_{|w-z|>\epsilon}\frac{d\sigma(w)}{w-z},
\label{eq:trunc}\\
\CC_*\sigma(z)&=\sup_{\epsilon>0}|\CC_\epsilon\sigma(z)|.
\label{eq:maximal}
\end{align}
Whenever the integral is absolutely convergent, set
\[
\CC\sigma(z)=\int\frac{d\sigma(w)}{w-z}.
\]
The supremum in \eqref{eq:maximal} may be taken over positive rational
\(\epsilon\): approximate any prescribed truncation radius from above
and apply the dominated convergence theorem. In particular, \(\CC_*\sigma\) is a Borel measurable function.

\subsection{The maximal Cauchy-transform estimate}
There is an absolute \(C_T<\infty\) such that
\begin{equation}\label{eq:weak}
\gamma\{z\in\C:\CC_*\sigma(z)>t\}
\leq \frac{C_T}{t}\TV{\sigma},
\qquad t>0.
\end{equation}
In this complex-measure form the estimate is displayed in
\cite[Section 2, equation (2-5) immediately before Lemma 4]{Yang};
see also \cite[Proposition 4.16]{TolsaBook}. It rests on Tolsa's
positive-measure estimate for \(\gamma_+\)
\cite[Proposition 2.1, p.~321]{Tolsa2002}, together with the comparison
\(\gamma\leq C\gamma_+\) and the semiadditivity of analytic capacity
\cite[Theorems 1.1 and 1.4]{Tolsa2003}: writing
\(\sigma=\sigma_1-\sigma_2+i\sigma_3-i\sigma_4\) with the four measures
positive and of total mass at most \(2\TV{\sigma}\), the inequality
\(\CC_*\sigma>t\) forces \(\CC_*\sigma_j>t/4\) for some \(j\), and
\eqref{eq:weak} follows after changing the absolute constant.

\subsection{Capacity continuity at finite-potential points}

The elementary area estimate
\begin{equation}\label{eq:area-kernel}
\sup_{w\in\C}\int_{B(a,r)}\frac{dA(z)}{|w-z|}
\leq 2\pi r
\end{equation}
will be used repeatedly. To verify it, apply the layer-cake formula
and the bound
\[
A\{z\in B(a,r):|w-z|^{-1}>t\}
\leq \min(\pi r^2,\pi t^{-2}).
\]
Integration over \(0<t<1/r\) and \(1/r<t<\infty\) gives \(2\pi r\).
Consequently, for every finite \(\sigma\),
\begin{equation}\label{eq:potential-ae}
I_\sigma(z):=\int\frac{d|\sigma|(w)}{|w-z|}<\infty
\quad\text{for area-a.e. }z,
\end{equation}
locally on \(\C\), by the Tonelli theorem. At those points the truncated
transforms converge to the absolutely convergent transform.

\begin{lemma}[Capacity-continuity at a finite-potential point]
\label{lem:continuity}
Let \(\sigma\) be a finite compactly supported complex measure and let
\(a\in\C\) satisfy \(I_\sigma(a)<\infty\).
Given \(\delta,\beta>0\), there exists \(r_0>0\) such that, for every
\(0<r<r_0\), there is a Borel set
\(E_r\subset\overline{B(a,r)}\) with
\begin{equation}\label{eq:small-E}
\gamma(E_r)<\beta r
\end{equation}
and
\begin{equation}\label{eq:cap-cont}
|\CC\sigma(z)-\CC\sigma(a)|\leq\delta
\quad\text{for area-a.e. }z\in B(a,r)\setminus E_r.
\end{equation}
\end{lemma}

\begin{proof}
Split the measure into its near and far parts:
\[
\sigma=\sigma_r^{\mathrm n}+\sigma_r^{\mathrm f},
\qquad
\sigma_r^{\mathrm n}=\sigma|_{B(a,2r)},\qquad
\sigma_r^{\mathrm f}=\sigma|_{\C\setminus B(a,2r)}.
\]
Put
\[
J(r)=\int_{B(a,2r)}\frac{d|\sigma|(w)}{|w-a|}.
\]
Finite potential implies \(|\sigma|(\{a\})=0\), and absolute continuity
of the integral gives \(J(r)\to0\). Moreover,
\begin{equation}\label{eq:near-bounds}
\TV{\sigma_r^{\mathrm n}}\leq2rJ(r),
\qquad
|\CC\sigma_r^{\mathrm n}(a)|\leq J(r).
\end{equation}

If \(|z-a|\leq r\) and \(|w-a|\geq2r\), then
\(|w-z|\geq|w-a|/2\), so
\begin{align}
|\CC\sigma_r^{\mathrm f}(z)-\CC\sigma_r^{\mathrm f}(a)|
&\leq
2r\int_{|w-a|\geq2r}\frac{d|\sigma|(w)}{|w-a|^2}
=:A(r).
\label{eq:far-bounds}
\end{align}
The estimate is uniform for \(|z-a|\leq r\), and \(A(r)\to0\).
Indeed,
\[
\frac{2r\,\mathbf1_{\{|w-a|\geq2r\}}}{|w-a|^2}
\leq\frac1{|w-a|}
\]
and the left side tends to zero for each \(w\neq a\).
The dominated convergence theorem applies by the finite-potential assumption.

Define
\[
E_r=
\left\{z\in\overline{B(a,r)}:
\CC_*\sigma_r^{\mathrm n}(z)>\delta/3\right\}.
\]
By \eqref{eq:weak} and \eqref{eq:near-bounds},
\begin{equation}\label{eq:cap-near}
\gamma(E_r)\leq\frac{3C_T}{\delta}\TV{\sigma_r^{\mathrm n}}
\leq\frac{6C_T}{\delta}\,rJ(r)=o(r).
\end{equation}
Choose \(r_0\) so small that for every \(0<r<r_0\),
\[
J(r)<\delta/3,\qquad A(r)<\delta/3,\qquad
\frac{6C_T}{\delta}J(r)<\beta.
\]
At area-almost every \(z\notin E_r\), the near transform converges
absolutely and has modulus at most \(\delta/3\). The decomposition of
the measure and \eqref{eq:near-bounds}--\eqref{eq:far-bounds} now give
\[
\begin{split}
|\CC\sigma(z)-\CC\sigma(a)|
&\leq
|\CC\sigma_r^{\mathrm n}(z)|
+|\CC\sigma_r^{\mathrm n}(a)|\\
&\qquad+
|\CC\sigma_r^{\mathrm f}(z)-\CC\sigma_r^{\mathrm f}(a)|
\leq\delta.
\end{split}
\]
This proves both assertions.
\end{proof}

\begin{remark}\label{rem:nullsets}
Lemma~\ref{lem:continuity} is the capacity-continuity statement of
\cite[Lemma 4]{Yang}, with a direct near--far proof. Its conclusion is
deliberately area-almost everywhere: an area-null set may carry
positive analytic capacity, so neither the null set where the
untruncated transform is undefined nor the closure of \(E_r\) is
adjoined to the exceptional set. The norming inequality
\eqref{eq:half-disk} accepts Borel exceptional sets and area integrals,
so nothing is lost.
\end{remark}

\section{A global Cauchy kernel and compact-set bounds}\label{sec:kernel}
\subsection{Construction of the global kernel}

Cauchy kernels with a single diagonal pole are classical on open
Riemann surfaces; compare Behnke--Stein \cite{BehnkeStein}, the
construction of Scheinberg \cite[Section 7, pp.~283--284]{Scheinberg},
and the recent parametric treatment of Forstneri\v{c}
\cite[Section 3]{Forstneric}. The following short argument keeps the
paper self-contained.

\begin{lemma}[Global Cauchy kernel]\label{lem:kernel}
There are \(Z\in\OO(M)\), with \(dZ\) nowhere zero, and a meromorphic
function \(Q\) on \(M\times M\) such that:
\begin{enumerate}[label=\textup{(\roman*)}]
\item \(Q\) is analytic away from the diagonal
\(\Delta=\{(p,p):p\in M\}\);
\item on an open neighborhood \(\mathcal N\) of \(\Delta\),
\begin{equation}\label{eq:kernel-principal}
Q(q,p)=\frac1{Z(q)-Z(p)}+H(q,p),
\end{equation}
where \(H\) is jointly analytic.
\end{enumerate}
\end{lemma}

\begin{proof}
The Gunning--Narasimhan theorem \cite{GN} supplies an analytic
function \(Z\) with no critical points. It is not required to be
globally injective.
Cover \(M\) by open sets \(W_\alpha\) on which \(Z\) is injective and set
\[
\mathcal N=\bigcup_\alpha W_\alpha\times W_\alpha.
\]
Inside \(\mathcal N\), the equation \(Z(q)=Z(p)\) holds exactly on
\(\Delta\). The function \(1/(Z(q)-Z(p))\) therefore has a simple
diagonal pole and no other poles in \(\mathcal N\).

Put \(X=M\times M\). An open Riemann surface is Stein, by the
Behnke--Stein theorem \cite{BehnkeStein}, and so is the product \(X\). Let \(\OO_X(\Delta)\) be the sheaf of meromorphic
functions with at most a simple pole on \(\Delta\), and let
\(\mathcal P_\Delta=\OO_X(\Delta)/\OO_X\) be its sheaf of principal
parts. The preceding local function specifies a global section of
\(\mathcal P_\Delta\): away from \(\Delta\) the quotient sheaf is zero.
The exact sequence
\[
0\longrightarrow\OO_X\longrightarrow\OO_X(\Delta)
\longrightarrow\mathcal P_\Delta\longrightarrow0
\]
and Cartan's Theorem B, \(H^1(X,\OO_X)=0\), lift this principal part to
a global section \(Q\in H^0(X,\OO_X(\Delta))\).
This is the required meromorphic function. Equality of its principal
part with the prescribed one means exactly that the difference in
\eqref{eq:kernel-principal} is analytic on \(\mathcal N\).
\end{proof}

Define a smooth positive area form on \(M\) by
\[
dA_Z=\frac{i}{2}\,dZ\wedge d\overline Z.
\]
In every injective \(Z\)-chart this is ordinary planar area. It is
equivalent on compact sets to any other smooth positive area form.

\subsection{Localization and uniform compact-set estimates}

\begin{lemma}[Localization and uniform kernel integrability]
\label{lem:local}
Let \(\nu\) be any finite complex measure with compact support
\(K_\nu\Subset M\). Every point of \(M\) has neighborhoods
\(V\Subset W\Subset M\) with the following properties:
\begin{enumerate}[label=\textup{(\roman*)}]
\item \(Z\) is injective on a neighborhood of \(\overline W\), and
\(\overline W\times\overline W\subset\mathcal N\).
\item There is \(\chi\in C_c^\infty(W)\), \(0\leq\chi\leq1\), equal
to \(1\) on a neighborhood of \(\overline V\).
\item With
\(\eta=(Z|_W)_*(\chi\nu)\), there is an analytic function
\(h\in\OO(V)\) such that, almost everywhere on \(V\),
\begin{equation}\label{eq:local-transform}
T\nu(p):=\int Q(q,p)\dd\nu(q)
=\CC\eta(Z(p))+h(p).
\end{equation}
\item There is \(B<\infty\), depending on the fixed neighborhoods and
\(K_\nu\), such that every planar disk
\(\overline{B(a,r)}\subset Z(V)\), with inverse image \(D_r\), satisfies
\begin{equation}\label{eq:kernel-L1}
\sup_{q\in K_\nu}\int_{D_r}|Q(q,p)|\dd A_Z(p)
\leq 2\pi r+B\pi r^2.
\end{equation}
\end{enumerate}
The transform \(T\nu\) is defined by an absolutely convergent integral
at almost every point and belongs to \(L^1_{\mathrm{loc}}(M,dA_Z)\).
\end{lemma}

\begin{proof}
Choose nested small neighborhoods using the openness of
\(\mathcal N\), the local injectivity of \(Z\), and local compactness.
In particular, choose them with enough margin that the asserted
analyticity and bounds hold on neighborhoods of the indicated compact
sets. A smooth cutoff \(\chi\) with the stated properties then exists.

For \(q\neq p\), \(p\in V\), write
\begin{equation}\label{eq:kernel-split}
Q(q,p)
=
\frac{\chi(q)}{Z(q)-Z(p)}
+R(q,p),
\qquad
R(q,p)=\chi(q)H(q,p)+(1-\chi(q))Q(q,p).
\end{equation}
The first terms involving \(\chi\) are taken to be zero outside \(W\).
For fixed \(q\), \(R(q,\cdot)\) is analytic on \(V\).
The \(\chi H\) term is bounded on its relevant compact product.
The other term vanishes near the diagonal with \(p\in\overline V\),
because \(\chi=1\) on a neighborhood of \(\overline V\); its remaining
compact support in \(q\) stays away from that diagonal.
Thus \(R\) extends across it and
\begin{equation}\label{eq:R-bound}
\sup_{q\in K_\nu,\ p\in V}|R(q,p)|\leq B<\infty.
\end{equation}
For every compact set \(L\Subset V\) and every integer \(m\geq0\),
the Cauchy estimates in the target coordinate also give
\[
\sup_{q\in K_\nu,\ p\in L}
\left|\partial_{Z(p)}^m R(q,p)\right|\leq B_{K_\nu,L,m}<\infty.
\]
These constants depend on the kernel, the compact sets, and the chosen
cutoff, and are independent of the measure \(\nu\).
Define
\[
h(p)=\int_{K_\nu}R(q,p)\dd\nu(q).
\]
The uniform bound gives continuity and permits integration around
triangles in a coordinate disk. Morera's theorem then proves that
\(h\) is analytic. Changing variables in the first term of
\eqref{eq:kernel-split} proves \eqref{eq:local-transform} wherever
the integrals converge absolutely.

For \eqref{eq:kernel-L1}, use \eqref{eq:kernel-split},
\eqref{eq:R-bound}, and \eqref{eq:area-kernel}. If \(\chi(q)\neq0\),
the singular term contributes at most \(2\pi r\); the regular term
contributes at most \(B\pi r^2\).
The Tonelli theorem therefore gives
\begin{equation}\label{eq:potential-bound}
\int_{D_r}\int_{K_\nu}|Q(q,p)|\dd|\nu|(q)\dd A_Z(p)
\leq (2\pi r+B\pi r^2)\TV{\nu}<\infty.
\end{equation}
Covering any compact subset of \(M\) by finitely many such disks proves
local integrability and almost-everywhere absolute convergence.
\end{proof}

\paragraph{Convention on the diagonal.}
In positive integrals such as \eqref{eq:potential-bound}, assign
\(|Q(q,p)|=+\infty\) when \(q=p\).
For each fixed \(q\), the diagonal point has zero \(p\)-area, so the
estimate is unchanged. The finite-potential set
\begin{equation}\label{eq:finite-potential}
\Omega_\nu=
\left\{p\in M:
\int_{K_\nu}|Q(q,p)|\dd|\nu|(q)<\infty\right\}
\end{equation}
has full area measure and automatically excludes every atom of
\(|\nu|\). Define \(T\nu\) on \(\Omega_\nu\) by the absolutely
convergent off-diagonal integral and give it any value on the remaining
null set when an \(L^1_{\mathrm{loc}}\)-representative is needed.
This convention avoids a missing diagonal term in the annihilator
identity when measures have atoms.

\section{The intrinsic existence theorem}\label{sec:intrinsic}

\subsection{Definitions and statement}

Let \(M\) be an open Riemann surface, as fixed in the introduction,
let \(1\leq p<\infty\), and let \(\mu\) be a finite positive Borel
measure with compact support
\[
K=\supp\mu\Subset M.
\]
We assume \(0<\mu(M)<\infty\).
Every \(f\in\OO(M)\) is bounded on \(K\), and hence belongs to
\(L^p(\mu)\) for \(1\leq p<\infty\). Define
\begin{equation}\label{eq:H}
\AP^p(M,\mu)=\overline{\OO(M)|_K}^{\,L^p(\mu)}.
\end{equation}

\begin{definition}\label{def:evaluation}
A point \(a\in M\) is a \emph{bounded point evaluation} if
\[
|f(a)|\leq C_a\norm{f}_{L^p(\mu)}
\qquad(f\in\OO(M))
\]
for some finite \(C_a\). It is an \emph{analytic bounded point evaluation}
if it has a neighborhood \(U\subset M\) and a constant \(C_U<\infty\)
such that
\begin{equation}\label{eq:abpe-def}
\sup_{a\in U}|f(a)|\leq C_U\norm{f}_{L^p(\mu)}
\qquad(f\in\OO(M)).
\end{equation}
The two sets of points are denoted by
\(\bpe_p(M,\mu)\) and \(\abpe_p(M,\mu)\).
\end{definition}

The estimate in this definition makes evaluation well-defined even
when different analytic functions determine the same \(L^p\)-class.
It also gives analytic representatives of all elements of the
completion on \(U\).

\begin{remark}[Location of the evaluations]\label{rem:hull}
Let
\[
\widehat K=\{a\in M:\ |f(a)|\leq\sup\nolimits_K|f|
\ \text{for all}\ f\in\OO(M)\}
\]
be the \(\OO(M)\)-convex hull of \(K\); it is compact, because an open
Riemann surface is Stein \cite{BehnkeStein}. If \(a\notin\widehat K\),
choose \(f\in\OO(M)\) with \(|f(a)|>\sup_K|f|\). Then
\(\norm{f^n}_{L^p(\mu)}\leq\mu(M)^{1/p}\bigl(\sup_K|f|\bigr)^n\),
while \(|f^n(a)|=|f(a)|^n\), so no evaluation inequality can hold at
\(a\). Hence
\[
\bpe_p(M,\mu)\subset\widehat K,
\]
and the evaluation disk produced in Theorem~\ref{thm:main} lies in
\(\widehat K\). This is the surface analogue of the classical inclusion
of the bounded point evaluations for \(P^p(\mu)\) in the polynomially
convex hull of the support \cite{Thomson,Conway}.
\end{remark}

\begin{theorem}\label{thm:main}
Let \(M\), \(\mu\), and \(1\leq p<\infty\) be as above. Then
\begin{equation}\label{eq:main}
\AP^p(M,\mu)\neq L^p(\mu)
\quad\Longleftrightarrow\quad
\abpe_p(M,\mu)\neq\varnothing.
\end{equation}
More precisely:
\begin{enumerate}[label=\textup{(\roman*)}]
\item If the closure is proper, there are a relatively compact
coordinate disk \(U\Subset M\) and \(C<\infty\) such that
\(\sup_U|f|\leq C\norm{f}_{L^p(\mu)}\) for every \(f\in\OO(M)\).
\item If \(\AP^p(M,\mu)=L^p(\mu)\), then
\begin{equation}\label{eq:atoms}
\bpe_p(M,\mu)=\{a\in M:\mu(\{a\})>0\}.
\end{equation}
At such an atom the evaluation functional on \(L^p(\mu)\) has norm
\(\mu(\{a\})^{-1/p}\).
\end{enumerate}
In particular, when \(\mu\) is atomless, density is equivalent to the
absence of any bounded point evaluation.
\end{theorem}

Neither the genus nor the topology of the ends of \(M\) is restricted.

\subsection{Distributional injectivity and the annihilator identity}

\begin{lemma}[Injectivity of the surface transform]\label{lem:injectivity}
If a finite compactly supported complex measure \(\nu\) satisfies
\(T\nu=0\) area-almost everywhere on \(M\), then \(\nu=0\).
\end{lemma}

\begin{proof}
For our planar convention, the fundamental-solution identity is
\[
\partial_{\bar z}\frac1{w-z}=-\pi\delta_w.
\]
It follows, as a distributional identity, that
\begin{equation}\label{eq:dbar-C}
\partial_{\bar z}\CC\eta=-\pi\eta.
\end{equation}
The interchange against a compactly supported smooth test function is
justified by \eqref{eq:area-kernel}.
Equivalently, the identity follows by integrating off a small circle
about \(w\), applying the Cauchy--Pompeiu formula, and letting its radius
decrease to zero.

Apply Lemma~\ref{lem:local} near an arbitrary point of \(M\).
On \(Z(V)\), write
\(\widetilde G(z)=T\nu((Z|_V)^{-1}(z))\).
The analytic remainder in \eqref{eq:local-transform} and
\eqref{eq:dbar-C} give
\begin{equation}\label{eq:dbar-local}
\partial_{\bar z}\widetilde G=-\pi\eta|_{Z(V)}
=-\pi (Z|_V)_*(\nu|_V).
\end{equation}
The last equality uses \(\chi=1\) near \(\overline V\) and the
injectivity of \(Z\) on \(W\).
If \(T\nu=0\) almost everywhere, the left side is zero, and consequently
\(\nu|_V=0\). Such neighborhoods cover \(M\), so \(\nu=0\).
\end{proof}

\begin{remark}
Equation \eqref{eq:dbar-local} is explicitly a statement in a coordinate
disk, with the measure pushed forward to that disk. A scalar measure
is not being identified, without explanation, with a global
\((0,1)\)-form.
\end{remark}

\begin{lemma}[Exact annihilator identity]\label{lem:annihilator}
Suppose that \(\nu\) is a finite compactly supported complex measure
with
\begin{equation}\label{eq:ann}
\int F\dd\nu=0\qquad(F\in\OO(M)).
\end{equation}
Then for every \(p\in\Omega_\nu\) and every \(f\in\OO(M)\),
\begin{equation}\label{eq:identity}
f(p)T\nu(p)=T(f\nu)(p).
\end{equation}
Both integrals on the right and left converge absolutely.
\end{lemma}

\begin{proof}
For fixed \(p\), consider
\[
F_{f,p}(q)=(f(q)-f(p))Q(q,p),\qquad q\neq p.
\]
Away from \(p\) it is analytic, since the kernel has no other
poles. Near \(p\), use the coordinate \(z=Z(q)\), \(a=Z(p)\).
The quotient
\[
\frac{f((Z|_W)^{-1}(z))-f(p)}{z-a}
\]
has a removable singularity at \(a\). The term involving \(H\) in
\eqref{eq:kernel-principal} is already analytic.
Thus \(F_{f,p}\) extends to an element of \(\OO(M)\).

Since \(f\) is bounded on the compact support of \(\nu\), membership
of \(p\) in \(\Omega_\nu\) gives absolute convergence of both transforms.
It also implies \(\nu(\{p\})=0\), by the diagonal convention.
Consequently, integrating the extended \(F_{f,p}\) and using
\eqref{eq:ann} gives
\[
0=\int (f(q)-f(p))Q(q,p)\dd\nu(q)
=T(f\nu)(p)-f(p)T\nu(p).
\]
This proves the identity. The same full-area set \(\Omega_\nu\)
works for every \(f\), because boundedness of \(f\) on the support
preserves absolute convergence.
\end{proof}

\subsection{Proof that non-density produces analytic evaluations}

\begin{proof}[Proof of Theorem~\ref{thm:main}\textup{(i)}]
Assume \(\AP^p(M,\mu)\neq L^p(\mu)\). Let \(q\) be the conjugate
exponent, \(1/p+1/q=1\), with \(q=\infty\) when \(p=1\). The
Hahn--Banach theorem and \(L^p\)-duality supply
\(0\neq g\in L^q(\mu)\) with
\begin{equation}\label{eq:g}
\int_K f g\dd\mu=0\qquad(f\in\OO(M)).
\end{equation}
We use the bilinear convention for the annihilator; for \(p=2\) this
amounts to taking the complex conjugate of a nonzero vector in the
usual orthogonal complement.
Set \(\nu=g\mu\). This is a nonzero finite complex measure, because,
by the H\"older inequality,
\[
\TV{\nu}=\int_K|g|\dd\mu
\leq\mu(K)^{1/p}\norm{g}_{L^q(\mu)}<\infty.
\]
Its support is contained in \(K\).

\paragraph{Step 1: choose a nonzero finite-potential point.}
By Lemmas~\ref{lem:local} and \ref{lem:injectivity},
\(G=T\nu\) is a nonzero \(L^1_{\mathrm{loc}}\)-function.
Choose a coordinate neighborhood \(V\) as in Lemma~\ref{lem:local}
on which its nonzero set has positive area.
There are \(\eta\) and an analytic \(h\) with
\[
\widetilde G(z)=\CC\eta(z)+\widetilde h(z),
\qquad z\in Z(V),
\]
almost everywhere, where \(\widetilde h=h\circ(Z|_V)^{-1}\).
By \eqref{eq:potential-ae}, \(I_\eta(z)<\infty\) almost everywhere.
By \eqref{eq:finite-potential}, \(\Omega_\nu\) has full surface area.
We may therefore select \(a\in Z(V)\), with inverse image \(p_0\), such
that
\begin{equation}\label{eq:choose-a}
p_0\in\Omega_\nu,\qquad I_\eta(a)<\infty,\qquad
G(p_0)=\CC\eta(a)+\widetilde h(a)\neq0.
\end{equation}
Put \(m=|G(p_0)|>0\).

\paragraph{Step 2: find a disk on which the transform is bounded below
apart from a small-capacity set.}
Apply Lemma~\ref{lem:continuity} with
\(\delta=m/4\) and \(\beta=\varepsilon_0/4\).
By shrinking \(r>0\), also arrange
\(\overline{B(a,r)}\Subset Z(V)\) and
\[
\sup_{z\in B(a,r)}
|\widetilde h(z)-\widetilde h(a)|\leq m/4.
\]
There is a Borel set \(E\subset\overline{B(a,r)}\) such that
\begin{equation}\label{eq:good-set}
\gamma(E)<\frac{\varepsilon_0r}{4}
<\frac{\varepsilon_0r}{2},
\qquad
|\widetilde G(z)|\geq m/2=:c
\end{equation}
for area-a.e. \(z\in B(a,r)\setminus E\).
The second inequality follows by the triangle inequality from
\(|\CC\eta(z)-\CC\eta(a)|\leq m/4\) and the bound for
\(\widetilde h\).

\paragraph{Step 3: transfer the good-set area norm to \(L^p(\mu)\).}
Let \(D_r=(Z|_V)^{-1}(B(a,r))\), and let
\[
A_r=\sup_{q\in K}\int_{D_r}|Q(q,p)|\dd A_Z(p)
\leq 2\pi r+B\pi r^2.
\]
Here Lemma~\ref{lem:local} is applied with the compact set \(K\), which
contains the supports of \(\nu\) and \(f\nu\) for every \(f\).
For \(f\in\OO(M)\), set \(F=f\circ(Z|_V)^{-1}\).
Using \eqref{eq:good-set}, Lemma~\ref{lem:annihilator}, the Tonelli
theorem, and the H\"older inequality, we get
\begin{align}
\int_{B(a,r)\setminus E}|F(z)|\dd A(z)
&\leq \frac1c\int_{B(a,r)}|F(z)\widetilde G(z)|\dd A(z)
\notag\\
&=\frac1c\int_{D_r}|T(f\nu)(p)|\dd A_Z(p)
\notag\\
&\leq\frac1c\int_K|f(q)g(q)|
 \left(\int_{D_r}|Q(q,p)|\dd A_Z(p)\right)\dd\mu(q)
\notag\\
&\leq\frac{A_r}{c}\norm{g}_{L^q(\mu)}
                    \norm{f}_{L^p(\mu)}.
\label{eq:transfer}
\end{align}
All identities involving the transforms hold area-almost everywhere,
and the application of the Tonelli theorem is justified because the
nonnegative double integral is finite, by \eqref{eq:potential-bound}.

\paragraph{Step 4: apply local norming.}
The function \(F\) is analytic on a neighborhood of
\(\overline{B(a,r)}\).
Apply Lemma~\ref{lem:norming} and \eqref{eq:transfer}:
\begin{equation}\label{eq:final-estimate}
\sup_{p\in D_{r/2}}|f(p)|
\leq
\frac{4C_0A_r}{\pi r^2c}\norm{g}_{L^q(\mu)}
\,\norm{f}_{L^p(\mu)}.
\end{equation}
The constant is finite and independent of \(f\) and of the evaluation
point in \(D_{r/2}\). This proves the asserted open set of bounded
evaluations.
\end{proof}

\begin{proposition}[Analytic representatives on the evaluation disk]
\label{prop:representatives}
If a disk \(U\) satisfies \eqref{eq:abpe-def}, restriction extends to a
bounded linear map
\[
R_U:\AP^p(M,\mu)\longrightarrow H^\infty(U),
\qquad \norm{R_Uh}_{\infty,U}\leq C_U\norm{h}_{L^p(\mu)}.
\]
Its values are analytic, and \(R_Uh=h\) \(\mu\)-almost everywhere
on \(K\cap U\).
\end{proposition}

\begin{proof}
Take \(f_n\in\OO(M)\) converging to \(h\) in \(L^p(\mu)\).
The evaluation estimate applied to \(f_n-f_m\) makes
\(f_n|_U\) a uniformly Cauchy sequence on \(U\).
Its uniform limit is bounded and analytic, and satisfies the stated
bound. A different approximating sequence has the same limit by the
same estimate. This proves well-definedness and linearity.
A subsequence of \(f_n\) converges to \(h\) \(\mu\)-almost everywhere;
on \(K\cap U\) its pointwise limit also equals the uniform limit.
This gives the last assertion.
\end{proof}

In particular, the constructed evaluations are analytic in the usual
sense for every element of the completed space.

\subsection{The converse, including atomic measures}

\begin{proof}[Proof of Theorem~\ref{thm:main}\textup{(ii)} and the converse]
Assume \(\AP^p(M,\mu)=L^p(\mu)\), and suppose evaluation at \(a\in M\)
is bounded. Let \(q\) be the conjugate exponent, with \(q=\infty\) when
\(p=1\). The evaluation extends uniquely to a bounded functional on
\(L^p(\mu)\), which \(L^p\)-duality represents in bilinear form as
\[
\Lambda_a(u)=\int_K u k_a\dd\mu,\qquad k_a\in L^q(\mu).
\]
Since \(\Lambda_a(1)=1\),
\begin{equation}\label{eq:kp-one}
\int_K k_a\dd\mu=1.
\end{equation}
For \(\varphi,f\in\OO(M)\), multiplicativity of evaluation gives
\[
\int_K f(\varphi-\varphi(a))k_a\dd\mu=0.
\]
The function \(\varphi\) is bounded on \(K\), so
\((\varphi-\varphi(a))k_a\in L^q(\mu)\).
Density yields
\begin{equation}\label{eq:joint-fiber}
(\varphi-\varphi(a))k_a=0
\quad\mu\text{-a.e.},\qquad \varphi\in\OO(M).
\end{equation}

To use these identities simultaneously, we need only countably many
functions. For each \(x\in M\setminus\{a\}\), point separation on the
Stein surface \(M\) supplies \(\varphi_x\in\OO(M)\) with
\(\varphi_x(x)\neq\varphi_x(a)\). The open sets
\[
V_x=\{y\in M:\varphi_x(y)\neq\varphi_x(a)\}
\]
cover \(M\setminus\{a\}\), which is second-countable and hence
Lindel\"of, so a countable subcollection \(V_{x_1},V_{x_2},\ldots\)
suffices. Applying \eqref{eq:joint-fiber} to the corresponding
countable family, and discarding the union of their measure-zero
exceptional sets, shows that \(k_a=0\) \(\mu\)-almost everywhere on
\(M\setminus\{a\}\). The same argument will be used on reduced Stein
curves in Section~\ref{sec:affine-transfer}.

Equation \eqref{eq:kp-one} now forces
\[
\mu(\{a\})>0,\qquad
k_a=\frac{\mathbf1_{\{a\}}}{\mu(\{a\})}
\quad\mu\text{-a.e.}
\]
Conversely, if \(a\) is an atom, then
\[
|f(a)|^p\mu(\{a\})\leq \int_K|f|^p\dd\mu.
\]
This proves \eqref{eq:atoms}; the representing density
\(\mu(\{a\})^{-1}\mathbf1_{\{a\}}\) has \(L^q\)-norm
\(\mu(\{a\})^{-1/p}\), including \(p=1\).

A finite measure has at most countably many atoms: for each positive
integer \(n\), there are only finitely many points with mass at least
\(1/n\), and every atom occurs in one of these sets.
No nonempty open subset of a Riemann surface is countable.
Therefore the bounded-evaluation set under density contains no
nonempty open subset, and \(\abpe_p(M,\mu)=\varnothing\).
Together with part (i), this proves \eqref{eq:main}.

If \(\mu\) is atomless, density gives no bounded point evaluation at
all. Conversely, non-density gives analytic bounded evaluations by
part (i). This establishes the final assertion of the theorem.
\end{proof}

\begin{remark}[Choice of kernel and local coordinate]\label{rem:kernel-choice}
If \(Q_1,Q_2\) have the same prescribed principal part for \(Z\),
their difference is globally analytic on \(M\times M\).
For an annihilating measure \(\nu\), integration in the first variable
therefore gives the same transform.
If \(Z'\) is another noncritical global function, set
\(a(p)=dZ(p)/dZ'(p)\), a nowhere-vanishing analytic function.
The principal parts of \(Q'(q,p)\) and \(a(p)Q(q,p)\) cancel,
so their difference is analytic in \(q\). Thus
\[
T'\nu(p)=a(p)T\nu(p)
\]
where the transforms are defined. The differential
\((T\nu)\,dZ\) is independent of these choices.
More generally, let \(\omega\) be a nowhere-vanishing analytic
\(1\)-form and let \(Q_\omega\) have principal part
\(1/(u(q)-u(p))\) in local primitives \(du=\omega\). Then
\[
Q_Z(q,p)=\frac{\omega(p)}{dZ(p)}Q_\omega(q,p)
\]
has the prescribed principal part for \(Z\), and
\((T_Z\nu)dZ=(T_\omega\nu)\omega\) for an annihilating measure.
The proof itself needs only one fixed kernel and one coordinate disk.
This observation will identify the explicit elliptic kernel with the
intrinsic construction.
\end{remark}

\begin{remark}[The planar case]\label{rem:planar}
For \(M=\C\), the choices \(Z(q)=q\), \(Q(q,p)=1/(q-p)\), and
\(H=0\) satisfy Lemma~\ref{lem:kernel} globally, \(dA_Z\) is planar
area, and \(T\nu=\CC\nu\). Theorem~\ref{thm:main} then reduces to the
existence part of Thomson's theorem \cite{Thomson}, in the capacity
formulation of \cite{ARS}: for a compactly supported measure,
polynomials and entire functions have the same \(L^p(\mu)\)-closure
and the same evaluation inequalities, by uniform Taylor approximation
on compact sets; compare Proposition~\ref{prop:affine-cartan} with
\(N=1\).
\end{remark}

\section{Approximation on reduced Stein curves}
\label{sec:stein-curves}
\label{sec:affine-transfer}

The intrinsic theorem extends to reduced Stein curves, including
singular curves and measures with atoms.  Algebraicity is not needed
for this extension.  The normalization reduces the analytic argument
to open Riemann surfaces, and a global analytic conductor function
transfers density back to the original curve.  Although a Stein curve
may have infinitely many singular points and irreducible components,
compact support makes only finitely many of them relevant to each
measure.  The construction below does not assume that the global
normalization algebra is a finite module, or that its quotient by the
original algebra is finite-dimensional.

Throughout this section, \(X\) is a second-countable reduced Stein
space of pure complex dimension one.  Disconnected spaces are allowed.
We use the analytic topology for neighborhoods and compact sets, and
write \(X_{\mathrm{reg}}\) for the regular locus.  The algebra
\[
\mathcal O(X)=\Gamma(X,\mathcal O_X)
\]
consists of analytic functions in the structure-sheaf sense: in a
local embedding of \(X\) as an analytic subspace of a domain in
Euclidean space, these functions are restrictions of ambient analytic
functions.  A function analytic only after passage to the
normalization need not belong to \(\mathcal O(X)\).

Let \(\mu\) be a finite positive Borel measure with compact support
\(K\subset X\), and let \(1\le p<\infty\).  We set
\[
\mathcal A^p(X,\mu)
 =\overline{\mathcal O(X)|_K}^{\,L^p(\mu)}.
\]
This agrees with the notation already used for open Riemann surfaces.

\begin{definition}\label{def:stein-abpe}\label{def:affine-abpe}
Bounded point evaluations and analytic bounded point evaluations for
\(\mathcal O(X)\) are defined word for word as in
Definition~\ref{def:evaluation}, with \(\mathcal O(X)\) in place of
\(\mathcal O(M)\); the corresponding sets are denoted by
\(\operatorname{bpe}_p(X,\mu)\) and \(\operatorname{abpe}_p(X,\mu)\).
At a singular point, the neighborhood \(U\) is a neighborhood in the
whole curve, so the estimate is required on every local branch.  When a
specified subalgebra of \(\mathcal O(X)\) is used instead, bounded and
analytic bounded point evaluations mean the same inequalities tested
on that subalgebra.
\end{definition}

\subsection{Analytic normalization and a global conductor}

Let
\[
\pi:M\longrightarrow X
\]
be the analytic normalization, and put
\(\Sigma=X\setminus X_{\mathrm{reg}}\).
The following lemma records both the local normalization facts and
the global multiplier needed for approximation.

\begin{lemma}[Analytic normalization and conductor]
\label{lem:stein-conductor}
The normalization has the following properties.
\begin{enumerate}
\item The map \(\pi\) is finite, surjective, and proper.  The space
 \(M\) is a countable disjoint union of open Riemann surfaces.
 The map \(\pi\) is an analytic isomorphism over \(X_{\mathrm{reg}}\).
\item The sets \(\Sigma\subset X\) and
 \(\pi^{-1}(\Sigma)\subset M\) are closed discrete sets.  In
 particular, they are countable.  Every compact subset of \(M\)
 meets only finitely many components of \(M\) and finitely many
 points of \(\pi^{-1}(\Sigma)\).
\item There are functions \(c\in\mathcal O(X)\) and
 \(\kappa=\pi^*c\in\mathcal O(M)\), with \(\kappa\) not identically
 zero on any component of \(M\), such that
 \begin{equation}\label{eq:stein-conductor-inclusion}
 \kappa\,\mathcal O(M)\subseteq\pi^*\mathcal O(X).
 \end{equation}
 They may be chosen so that
 \begin{equation}\label{eq:stein-conductor-zero-set}
 \kappa^{-1}(0)=\pi^{-1}(\Sigma).
 \end{equation}
 More precisely, at each \(s\in\Sigma\), choose a local
 coordinate \(\tau_t\) at every \(t\in\pi^{-1}(s)\).  There
 are positive integers \(m_t\) such that
 \begin{equation}\label{eq:local-conductor-jets}
 \bigoplus_{t\in\pi^{-1}(s)}
 \tau_t^{m_t}\mathbb C\{\tau_t\}
 \subseteq\mathcal O_{X,s}
 \subseteq
 \bigoplus_{t\in\pi^{-1}(s)}\mathbb C\{\tau_t\},
 \end{equation}
 and \(\kappa\) can be chosen to have order \(m_t\) at every such
 \(t\).
\end{enumerate}
\end{lemma}

\begin{proof}
The analytic normalization theorem gives a finite proper surjective
map from a normal reduced complex space, with finite fibers, and
identifies the normalization with \(X\) over the regular locus.
For the construction and its local algebra, see
\cite[Chapter VI, Definition 2, p.~114, Theorem 4,
pp.~118--120, and Theorem \(4'\), p.~120]{Narasimhan1966}, and
\cite[Chapters VI and VIII]{GrauertRemmert}.
Normal analytic curves are nonsingular
\cite[Chapter VI, Theorem 2, p.~115]{Narasimhan1966}.
The normalization of a Stein space is Stein, by
\cite[Theorem 1]{Narasimhan1962}.  Consequently the connected
components of \(M\) are noncompact Riemann surfaces: a positive-
dimensional compact component would have only constant analytic
functions by the maximum modulus principle, contrary to point
separation on a Stein space.  Second countability implies that there
are at most countably many components.

The singular locus of a reduced curve is a closed analytic subset
of dimension zero, and hence is closed discrete.  Its inverse image
under the finite normalization map is likewise closed discrete.
A closed discrete subset meets each compact set in finitely many
points.  The components of the manifold \(M\) are open; their
cover of a compact set has a finite subcover.  These observations
prove the second assertion.

We give the local denominator argument needed for the last
assertion.  At \(s\in\Sigma\), write
\[
R_s=\mathcal O_{X,s},\qquad
\widetilde R_s=(\pi_*\mathcal O_M)_s
 =\bigoplus_{t\in\pi^{-1}(s)}\mathbb C\{\tau_t\}.
\]
The local ring \(R_s\) is reduced, and its normalization
\(\widetilde R_s\) is a finite \(R_s\)-module inside its total
ring of fractions.  Choose finite module generators and clear their
denominators.  This produces a nonzerodivisor \(d_s\in R_s\)
such that
\[
d_s\widetilde R_s\subseteq R_s.
\]
This is the local analytic conductor argument; see also
\cite[Chapter VI, Lemma 1, Proposition 1, and the following
Remark, pp.~110--111]{Narasimhan1966}.
On the branch at \(t\), the germ of \(d_s\) has the form
\[
d_{s,t}=\tau_t^{r_t}u_t,
\qquad r_t\ge0,
\]
where \(u_t\) is an invertible analytic germ.  It follows that
\[
d_s\widetilde R_s
 =\bigoplus_{t\in\pi^{-1}(s)}
   \tau_t^{r_t}\mathbb C\{\tau_t\}.
\]
Choose \(m_t\ge\max\{1,r_t\}\).  Then the ideal on the
left of \eqref{eq:local-conductor-jets} is contained in
\(d_s\widetilde R_s\), and hence in \(R_s\).
In fact it is an ideal of \(\widetilde R_s\) contained in
\(R_s\), so it lies in the local conductor.

The effective divisor
\[
D=\sum_{t\in\pi^{-1}(\Sigma)}m_t[t]
\]
is locally finite on \(M\).  The Weierstrass theorem on open
Riemann surfaces gives, on each component of \(M\), an analytic
function with exactly this prescribed zero divisor
\cite[Theorem 26.5, pp.~203--204]{Forster1981}.  The functions on the disjoint
components define \(\kappa\in\mathcal O(M)\), not identically zero on
any component, with divisor \(D\).  If a component has no prescribed
zeros, its function may be chosen to be one.

For any \(b\in\mathcal O(M)\), the germ of \(\kappa b\) at the
fiber over \(s\in\Sigma\) belongs to the first ideal in
\eqref{eq:local-conductor-jets}, and therefore to \(R_s\).
Away from \(\Sigma\), descent is automatic because \(\pi\)
is an isomorphism there.  Thus \(\kappa b\), considered as a section of
\(\pi_*\mathcal O_M\), belongs locally everywhere to its
subsheaf \(\mathcal O_X\).  These local descended functions
agree, since their pullbacks agree and the pullback is injective.
They consequently define a global element of \(\mathcal O(X)\).
Taking \(b=1\) gives \(\kappa=\pi^*c\) for some
\(c\in\mathcal O(X)\); arbitrary \(b\) gives
\eqref{eq:stein-conductor-inclusion}.  The prescribed divisor
gives \eqref{eq:stein-conductor-zero-set}.
\end{proof}

\begin{remark}\label{rem:local-versus-global-normalization}
The finite-module assertion in the analytic normalization theorem is
sheaf-theoretic and local: the normalization sheaf is locally a finite
module over the original structure sheaf.
The proof above uses finite module generators only at a single
singularity at a time.  It makes no assertion that
\(\mathcal O(M)\) is a finite module over
\(\pi^*\mathcal O(X)\), or that their global quotient is
finite-dimensional.  The relation between analytic normalization
and global function rings requires this distinction; see
\cite{AcquistapaceBrogliaFernando}.  An example with an infinite-
dimensional global quotient is given below.
\end{remark}

We also record the componentwise form of the intrinsic theorem.
Suppose \(\nu\) is a finite positive Borel measure with compact
support in \(M=\coprod_{j\in J}M_j\).  Only finitely many
components meet its support; call their index set \(J_0\subset J\),
and put \(\nu_j=\nu|_{M_j}\).  Analytic functions on the
components can be chosen independently.  Under the natural
identification of the \(L^p\)-spaces, this gives
\begin{equation}\label{eq:intrinsic-finite-components}
\mathcal A^p(M,\nu)
 =\bigoplus_{j\in J_0}\mathcal A^p(M_j,\nu_j)
 \subseteq
 \bigoplus_{j\in J_0}L^p(\nu_j)=L^p(\nu).
\end{equation}
Indeed, restrictions of global analytic functions give the indicated
component closures, and finitely many approximations on these
components can be combined into one global analytic function, set
equal to zero on all remaining components.  Thus failure of density
occurs on one component, where Theorem~\ref{thm:main} supplies
an open set of analytic bounded point evaluations.  Its bound also
holds for the norm on all of \(M\).  A component of zero measure
has no bounded point evaluations: its indicator is a global analytic
function of zero \(L^p\)-norm and value one there.

\subsection{A Borel lift which preserves singular atoms}

For each \(s\in\Sigma\), choose one point
\(\widetilde s\in\pi^{-1}(s)\).  Define
\[
\varsigma:X\longrightarrow M
\]
by the inverse of \(\pi\) on \(X_{\mathrm{reg}}\), and by
\(\varsigma(s)=\widetilde s\) on \(\Sigma\).
This is a Borel measurable map: its restriction to
\(X_{\mathrm{reg}}\) is continuous, and its values on the
countable Borel set \(\Sigma\) were specified point by point.
Set
\begin{equation}\label{eq:selected-lift}
\nu=\varsigma_*\mu.
\end{equation}
In particular, the full mass of each singular atom is placed at one
normalization point.

\begin{lemma}[Isometric lift]\label{lem:selected-lift}
The measure \(\nu\) is a finite positive Borel measure with
compact support contained in \(\pi^{-1}(K)\), and
\(\pi_*\nu=\mu\).  The pullback map
\[
U:L^p(\mu)\longrightarrow L^p(\nu),\qquad Uf=f\circ\pi,
\]
is a surjective linear isometry.  At most one point of each fiber
of \(\pi\) is an atom of \(\nu\).
\end{lemma}

\begin{proof}
The identity \(\pi\circ\varsigma=\operatorname{id}_X\)
gives \(\pi_*\nu=\mu\) and
\[
\int_M|f\circ\pi|^p\,d\nu
 =\int_X|f|^p\,d\mu.
\]
Properness makes \(\pi^{-1}(K)\) compact.  It is a closed set
carrying all of \(\nu\), so it contains the support of \(\nu\).

The Borel set
\[
S=\pi^{-1}(X_{\mathrm{reg}})
 \cup\{\widetilde s:s\in\Sigma\}
\]
carries all of \(\nu\), and
\(\varsigma\circ\pi=\operatorname{id}\) on \(S\).
Given a Borel measurable representative \(u\in L^p(\nu)\),
the function \(f=u\circ\varsigma\) is Borel measurable,
belongs to \(L^p(\mu)\), and satisfies
\(f\circ\pi=u\) \(\nu\)-almost everywhere.  This proves
surjectivity.  The construction assigns positive mass to at most
one point of each singular fiber, and regular fibers are singletons.
\end{proof}

If \(\mu(\Sigma)=0\), this lift is independent of the choices.
In particular, it is canonical for atomless measures, because
\(\Sigma\) is countable.  For measures with singular atoms,
the selected lift gives the isometry needed below.  Distributing a
single atom among several branches generally destroys surjectivity
of the pullback on \(L^p\).

\begin{proposition}[Density is preserved by normalization]
\label{prop:conductor-density}
For the selected lift \eqref{eq:selected-lift},
\begin{equation}\label{eq:normalization-density}
\mathcal A^p(X,\mu)=L^p(\mu)
\quad\Longleftrightarrow\quad
\mathcal A^p(M,\nu)=L^p(\nu).
\end{equation}
\end{proposition}

\begin{proof}
Let
\[
G=\pi^*\mathcal O(X),\qquad B=\mathcal O(M),\qquad
H_G=\overline G^{\,L^p(\nu)}.
\]
Under Lemma~\ref{lem:selected-lift}, the left side of
\eqref{eq:normalization-density} is \(H_G=L^p(\nu)\).
The inclusion \(G\subseteq B\) proves one implication.

Conversely, suppose \(B\) is dense in \(L^p(\nu)\), and
choose \(\kappa\) from Lemma~\ref{lem:stein-conductor}.
Multiplication by \(\kappa\) is bounded on \(L^p(\nu)\), since
the support of \(\nu\) is compact.  The conductor inclusion
\(\kappa B\subseteq G\) therefore yields
\[
\kappa L^p(\nu)\subseteq H_G.
\]
With \(N_\kappa=\kappa^{-1}(0)\),
\begin{equation}\label{eq:conductor-range}
\overline{\kappa L^p(\nu)}^{\,L^p(\nu)}
 =\{u\in L^p(\nu):u=0\ \nu\text{-almost everywhere on }N_\kappa\}.
\end{equation}
One inclusion is immediate.  For the other, if \(u=0\) on
\(N_\kappa\), define the Borel measurable functions
\[
v_n=\frac{u}{\kappa}\,\mathbf1_{\{|\kappa|\ge1/n\}},
\]
with value zero where \(|\kappa|<1/n\).  Then
\(v_n\in L^p(\nu)\) and
\[
\kappa v_n=u\mathbf1_{\{|\kappa|\ge1/n\}}\longrightarrow u
\quad\text{in }L^p(\nu)
\]
by the dominated convergence theorem.  This step uses \(p<\infty\).

Only the finite set \(N_\kappa\cap\pi^{-1}(K)\) can carry measure.
Let its atoms be \(T=\{t_1,\ldots,t_m\}\).  If \(m=0\),
\eqref{eq:conductor-range} already proves the claim.  Otherwise,
the points \(x_i=\pi(t_i)\) are distinct by
Lemma~\ref{lem:selected-lift}.  Analytic functions on a Stein
space separate points.  For each \(i\ne j\), choose
\(\varphi_{ij}\in\mathcal O(X)\) with
\(\varphi_{ij}(x_i)\ne\varphi_{ij}(x_j)\), and set
\[
\ell_i(x)=\prod_{j\ne i}
 \frac{\varphi_{ij}(x)-\varphi_{ij}(x_j)}
      {\varphi_{ij}(x_i)-\varphi_{ij}(x_j)}.
\]
The empty product is one.  These functions satisfy
\(\ell_i(x_j)=\delta_{ij}\).
Given \(u\in L^p(\nu)\), its values at the atoms \(t_i\)
are well-defined.  The function
\[
f=\sum_{i=1}^m u(t_i)\ell_i\in\mathcal O(X)
\]
has \((f\circ\pi)(t_i)=u(t_i)\).  Thus
\(u-f\circ\pi\) vanishes \(\nu\)-almost everywhere on
\(N_\kappa\), and belongs to \(H_G\) by
\eqref{eq:conductor-range}.  Since \(f\circ\pi\in G\),
we conclude that \(u\in H_G\).  Hence \(H_G=L^p(\nu)\).
\end{proof}

This proposition asserts equivalence of density.  It does not assert
that the two completed subspaces coincide when they are proper.
Examples below distinguish these statements.

\subsection{The theorem for reduced Stein curves}

\begin{theorem}\label{thm:stein-dichotomy}
Let \(X\) be a second-countable reduced Stein space of pure
dimension one, let \(\mu\) be a finite positive Borel measure
with compact support in \(X\), and let \(1\le p<\infty\).
Then
\begin{equation}\label{eq:stein-dichotomy}
\mathcal A^p(X,\mu)\ne L^p(\mu)
\quad\Longleftrightarrow\quad
\operatorname{abpe}_p(X,\mu)\ne\varnothing.
\end{equation}
In the nondense case, an open coordinate disk of analytic bounded
point evaluations can be chosen in \(X_{\mathrm{reg}}\).

If \(\mathcal A^p(X,\mu)=L^p(\mu)\), then
\begin{equation}\label{eq:stein-bpe-atoms}
\operatorname{bpe}_p(X,\mu)
 =\{a\in X:\mu(\{a\})>0\}.
\end{equation}
At an atom \(a\), the evaluation norm in this dense case equals
\(\mu(\{a\})^{-1/p}\).  Consequently atomlessness is not
required in \eqref{eq:stein-dichotomy}; for atomless measures,
density is also equivalent to the absence of every bounded point
evaluation.
\end{theorem}

\begin{proof}
When \(\mu=0\), the completed space equals \(L^p(\mu)=\{0\}\),
and the constant function one excludes every bounded point evaluation.
Assume henceforth that \(\mu\ne0\).

If \(\mathcal A^p(X,\mu)\) is proper, choose the selected
lift \(\nu\).  Proposition~\ref{prop:conductor-density} gives
\[
\mathcal A^p(M,\nu)\ne L^p(\nu).
\]
By Theorem~\ref{thm:main} and
\eqref{eq:intrinsic-finite-components}, there are a nonempty open
set \(W\subset M\) and a constant \(C<\infty\) such that
\[
\sup_{t\in W}|b(t)|\le C\|b\|_{L^p(\nu)}
\qquad(b\in\mathcal O(M)).
\]
The closed discrete set \(\pi^{-1}(\Sigma)\) cannot contain
the open set \(W\).  Choose a smaller coordinate disk
\(W_0\subset W\setminus\pi^{-1}(\Sigma)\).  The map
\(\pi\) is an isomorphism from \(W_0\) onto an open coordinate
disk \(U_0\subset X_{\mathrm{reg}}\).  For
\(f\in\mathcal O(X)\),
\[
\sup_{x\in U_0}|f(x)|
 =\sup_{t\in W_0}|f(\pi(t))|
 \le C\|f\circ\pi\|_{L^p(\nu)}
 =C\|f\|_{L^p(\mu)}.
\]
This proves the forward implication and the regular-point assertion.

For the converse and the statement about atoms, assume that
\(\mathcal A^p(X,\mu)=L^p(\mu)\), and that evaluation at
\(a\in X\) is bounded.  The proof of Theorem~\ref{thm:main}(ii)
applies word for word: it uses only the representation of the extended
evaluation by a density in \(L^q(\mu)\), the boundedness of
multiplication by each \(\varphi\in\mathcal O(X)\) on \(L^p(\mu)\),
point separation by \(\mathcal O(X)\) on the Stein space \(X\), and
the Lindel\"of property of \(X\setminus\{a\}\), which holds by second
countability.  It yields \(\mu(\{a\})>0\) and the representing density
\(\mu(\{a\})^{-1}\mathbf1_{\{a\}}\), of \(L^q\)-norm
\(\mu(\{a\})^{-1/p}\); conversely, every atom is a bounded point
evaluation, because
\(\mu(\{a\})|f(a)|^p\le\|f\|_{L^p(\mu)}^p\).  This proves
\eqref{eq:stein-bpe-atoms} and the norm assertion.

A finite measure has at most countably many atoms.  Every nonempty
open subset of a reduced pure one-dimensional complex space meets
the regular locus and contains a regular coordinate disk; it is
therefore uncountable.  Under density, the bounded point evaluations
cannot contain a nonempty open set.  Hence there are no analytic
bounded point evaluations, proving the converse in
\eqref{eq:stein-dichotomy}.  The assertion for atomless measures
now follows as well.
\end{proof}

\begin{remark}
Pure dimension one excludes isolated zero-dimensional components.
Without this hypothesis, an isolated atom is itself an open evaluation
neighborhood, although analytic functions may be dense in the
associated \(L^p\)-space.  One could allow zero-dimensional
components by modifying the definition to require a one-dimensional
evaluation neighborhood; we retain the stated pure-dimension
hypothesis.
\end{remark}

\subsection{Exact transfer of analytic evaluation neighborhoods}

For the existence theorem, a regular evaluation disk was sufficient.
The conductor also identifies the evaluation set at singular points.
For this purpose the measure upstairs may be any positive lift,
including one that divides singular atoms between several branches.

\begin{proposition}[Evaluation neighborhoods under normalization]
\label{prop:exact-abpe-transfer}
Let \(\rho\) be a finite positive Borel measure on \(M\) with
\(\pi_*\rho=\mu\).  Put
\[
E_X=\operatorname{abpe}_p(X,\mu),\qquad
E_M=\operatorname{abpe}_p(M,\rho),
\]
using all analytic functions on the indicated spaces.  Then
\begin{equation}\label{eq:exact-abpe-transfer}
E_X
 =\{x\in X:\pi^{-1}(x)\subseteq E_M\}
 =X\setminus\pi(M\setminus E_M).
\end{equation}
\end{proposition}

\begin{proof}
The measure \(\rho\) is carried by \(\pi^{-1}(K)\), since
it is positive and its pushforward is carried by \(K\).
Thus it has compact support.  For every \(f\in\mathcal O(X)\),
\begin{equation}\label{eq:any-lift-norm}
\|f\circ\pi\|_{L^p(\rho)}=\|f\|_{L^p(\mu)}.
\end{equation}
Choose \(\kappa=\pi^*c\) from Lemma~\ref{lem:stein-conductor}.

Suppose \(x\in E_X\), with evaluation neighborhood \(U\)
and constant \(C\).  Fix \(t\in\pi^{-1}(x)\).  Choose
a coordinate disk \(D\) about \(t\) whose closure is contained
in \(\pi^{-1}(U)\), and whose boundary avoids the isolated
zeros of \(\kappa\).  Set
\[
m_D=\min_{\partial D}|\kappa|>0,
\qquad C_\kappa=\max\{1,\|\kappa\|_{L^\infty(\rho)}\}.
\]
For \(b\in\mathcal O(M)\), the conductor inclusion gives
\(f_b\in\mathcal O(X)\) with \(\kappa b=f_b\circ\pi\).
The evaluation bound on \(U\) and
\eqref{eq:any-lift-norm} imply
\[
\sup_{\partial D}|b|
 \le\frac{1}{m_D}\sup_{\partial D}|\kappa b|
 \le\frac{C}{m_D}\|f_b\|_{L^p(\mu)}
 =\frac{C}{m_D}\|\kappa b\|_{L^p(\rho)}
 \le\frac{CC_\kappa}{m_D}\|b\|_{L^p(\rho)}.
\]
The maximum modulus principle gives the same estimate throughout
\(D\).  Hence \(t\in E_M\), and the argument applies to
every point over \(x\).  It also applies when \(\kappa(t)=0\):
division occurred only on the boundary of \(D\).

Conversely, suppose the finite fiber \(\pi^{-1}(x)\) is
contained in \(E_M\).  Choose evaluation neighborhoods
\(W_1,\ldots,W_s\) covering this fiber, with constants
\(C_1,\ldots,C_s\).  Put \(W=\bigcup_jW_j\) and
\(C=\max_j C_j\).  A proper continuous map between these
locally compact Hausdorff spaces is closed, so
\[
U=X\setminus\pi(M\setminus W)
\]
is an open neighborhood of \(x\), with
\(\pi^{-1}(U)\subseteq W\).  For \(f\in\mathcal O(X)\),
\[
\sup_{y\in U}|f(y)|
 =\sup_{t\in\pi^{-1}(U)}|f(\pi(t))|
 \le C\|f\circ\pi\|_{L^p(\rho)}
 =C\|f\|_{L^p(\mu)}.
\]
Thus \(x\in E_X\), proving
\eqref{eq:exact-abpe-transfer}.
\end{proof}

At a regular point the fiber is a singleton.  At a singular point,
every local branch must have an evaluation neighborhood.  This
all-fibers statement concerns analytic bounded point evaluations.
An individual bounded evaluation at a singular atom need not lift
to bounded evaluations at all of its normalization points.

\begin{corollary}[Analytic representatives at singular points]
\label{cor:stein-analytic-representatives}
\label{cor:affine-analytic-representatives}
Every element of \(\mathcal A^p(X,\mu)\) has a canonical
analytic representative on \(E_X\), in the structure-sheaf sense.
On each neighborhood \(U\) with a uniform evaluation bound, the
representative satisfies that bound and agrees with the original
element \(\mu\)-almost everywhere on \(U\).
\end{corollary}

\begin{proof}
Let \(f_n\in\mathcal O(X)\) converge to \(u\) in
\(L^p(\mu)\).  The evaluation inequality on \(U\) makes
\(f_n|_U\) uniformly Cauchy.  Its limit \(F_U\) is independent
of the approximating sequence and satisfies
\[
\sup_U|F_U|\le C_U\|u\|_{L^p(\mu)}.
\]
A subsequence converges to \(u\) \(\mu\)-almost everywhere,
so \(F_U=u\) almost everywhere on \(U\).  The limits agree
on overlapping evaluation neighborhoods and define a single function
\(F\) on \(E_X\).  At regular points, analyticity follows from
the Weierstrass convergence theorem.

Fix a singular point \(s\in E_X\).  With the local notation
of Lemma~\ref{lem:stein-conductor}, put
\[
R=\mathcal O_{X,s},\qquad
\widetilde R=\bigoplus_{t\in\pi^{-1}(s)}
 \mathbb C\{\tau_t\},\qquad
I=\bigoplus_{t\in\pi^{-1}(s)}
 \tau_t^{m_t}\mathbb C\{\tau_t\}\subseteq R.
\]
Let \(J\) record the Taylor coefficients of orders
\(0,\ldots,m_t-1\) on each branch.  Then
\[
J:\widetilde R\longrightarrow
 \bigoplus_{t\in\pi^{-1}(s)}\mathbb C^{m_t},
\qquad \ker J=I,
\qquad R=J^{-1}(J(R)).
\]
For the last equality, a germ with the same jets as an element of
\(R\) differs from it by an element of \(I\subseteq R\).
The linear subspace \(J(R)\) of the finite-dimensional target is
closed.

Choose small closed coordinate disks around the points above \(s\),
all lying over an evaluation neighborhood.  On these disks the
pullbacks \(f_n\circ\pi\) converge uniformly to
\(F\circ\pi\).  The Weierstrass convergence theorem makes
the limit analytic on every branch, and the Cauchy integral formula
gives convergence of all the finitely many jets recorded by \(J\).
Each approximating germ belongs to \(R\), so its jets lie in
\(J(R)\).  The limiting jets do also.  The equality
\(R=J^{-1}(J(R))\) therefore places the limiting germ in
\(R\).  This is precisely structure-sheaf analyticity of \(F\)
at \(s\), rather than merely analyticity on its normalization.
\end{proof}

\subsection{Closed analytic curves and ambient entire functions}

Suppose now that \(X\subset\mathbb C^N\) is a closed reduced
analytic subset of pure dimension one.  Such an \(X\) is a Stein
space.  Define
\[
\mathcal P^p(X,\mu)
 =\overline{\mathbb C[z_1,\ldots,z_N]|_X}^{\,L^p(\mu)},
\qquad
\mathcal E^p(X,\mu)
 =\overline{\mathcal O(\mathbb C^N)|_X}^{\,L^p(\mu)}.
\]
For polynomial restrictions write
\(\operatorname{bpe}^{\mathrm{pol}}_p(X,\mu)\) and
\(\operatorname{abpe}^{\mathrm{pol}}_p(X,\mu)\).

\begin{proposition}[Extension and polynomial approximation]
\label{prop:affine-cartan}
Every function in \(\mathcal O(X)\) extends to an entire function
on \(\mathbb C^N\), and is a locally uniform limit on \(X\)
of ambient polynomial restrictions.  Consequently
\begin{equation}\label{eq:affine-analytic-closure}
\mathcal P^p(X,\mu)
 =\mathcal E^p(X,\mu)
 =\mathcal A^p(X,\mu).
\end{equation}
The sets of bounded point evaluations and analytic bounded point
evaluations are identical for polynomial restrictions, entire
restrictions, and all of \(\mathcal O(X)\).
\end{proposition}

\begin{proof}
Let \(i:X\hookrightarrow\mathbb C^N\) be the closed analytic
embedding and \(\mathcal I_X\) its coherent ideal sheaf.
Coherence is Oka's coherence theorem; see
\cite[Chapter IV, Theorem 5, p.~77]{Narasimhan1966}.
The exact sequence
\[
0\longrightarrow\mathcal I_X
\longrightarrow\mathcal O_{\mathbb C^N}
\longrightarrow i_*\mathcal O_X
\longrightarrow0
\]
and Cartan's Theorem B \cite[Chapter IV]{GrauertRemmert-Stein} give
\(H^1(\mathbb C^N,\mathcal I_X)=0\), so restriction on
global sections is surjective.  This is the Cartan extension
theorem; see also
\cite[Section 2, item (ii)]{ForstnericICM2026}.
Thus, for \(f\in\mathcal O(X)\), choose
\(F\in\mathcal O(\mathbb C^N)\) with \(F|_X=f\).

The Taylor
polynomials \(P_n\) of \(F\) converge uniformly on every compact
subset of \(\mathbb C^N\).  Their restrictions converge locally
uniformly to \(f\) on \(X\), and in particular converge in
\(L^p(\mu)\), since \(K\) is compact and \(\mu\) is finite.
The inclusions of the approximating algebras now imply
\eqref{eq:affine-analytic-closure}.

If evaluation at \(a\in X\) is bounded on polynomial
restrictions, apply its inequality to \(P_n|_X\) and pass to
the limit using convergence on \(K\cup\{a\}\).  The same
constant works for \(f\).  If an evaluation inequality holds
uniformly on a neighborhood \(U\), first shrink \(U\) to have
compact closure in \(X\).  Uniform convergence on
\(K\cup\overline U\), together with \(L^p\)-convergence,
passes that inequality to \(f\).  The converse implications
follow from inclusion of the polynomial algebra.  The intermediate
entire algebra therefore gives the same evaluation sets as well.
\end{proof}

\begin{corollary}[Closed analytic curves]
\label{thm:affine-dichotomy}
Let \(X\subset\mathbb C^N\) be a closed reduced analytic
subset of pure dimension one, let \(\mu\) be a finite positive
Borel measure with compact support in \(X\), and let
\(1\le p<\infty\).  Then
\begin{equation}\label{eq:affine-dichotomy}
\mathcal P^p(X,\mu)\ne L^p(\mu)
\quad\Longleftrightarrow\quad
\operatorname{abpe}^{\mathrm{pol}}_p(X,\mu)\ne\varnothing.
\end{equation}
The same assertion holds for ambient entire restrictions and for
\(\mathcal O(X)\).  In the nondense case, an evaluation disk
can be chosen in \(X_{\mathrm{reg}}\).  If the polynomial
restrictions are dense, then
\begin{equation}\label{eq:affine-bpe-atoms}
\operatorname{bpe}^{\mathrm{pol}}_p(X,\mu)
 =\{a\in X:\mu(\{a\})>0\},
\end{equation}
with norm \(\mu(\{a\})^{-1/p}\) at each atom.
In particular, all these conclusions hold for reduced affine
algebraic curves, with any finite number of irreducible components.
\end{corollary}

\begin{proof}
Combine Theorem~\ref{thm:stein-dichotomy} with
Proposition~\ref{prop:affine-cartan}.  A reduced affine
algebraic curve is a closed reduced analytic curve, so it is included.
\end{proof}

For a smooth closed analytic curve, the space \(X\) itself is a
disjoint union of open Riemann surfaces, and
\(\mathcal P^p(X,\mu)=\mathcal A^p(X,\mu)\) follows
directly from extension and Taylor approximation.  In particular,
the smooth affine algebraic conclusion has no genus restriction.

\begin{remark}[The closed embedding and compact support]
The word \emph{closed} is essential to the comparison with the
ambient algebra.  Consider the nonclosed embedding
\(X=\mathbb C^*\subset\mathbb C\).  The function \(1/z\)
belongs to \(\mathcal O(X)\) but is not the restriction of an
entire function on \(\mathbb C\).  For normalized arc length
\(\mu\) on the unit circle, Laurent polynomials lie in
\(\mathcal O(X)\) and are dense in \(L^p(\mu)\), by the
Stone--Weierstrass theorem and density of continuous functions in
\(L^p\).  Ambient entire restrictions have a proper closure:
the nonzero bounded functional
\[
u\longmapsto\int z u(z)\,d\mu(z)
\]
annihilates all such restrictions by the Cauchy integral theorem,
but takes the value one at \(u(z)=\overline z\).
Thus the entire and intrinsic closures actually differ in this
nonclosed embedding.  The closed algebraic embedding
\(\{(z,w):zw=1\}\subset\mathbb C^2\) has no such problem;
its ambient polynomial restrictions already include \(1/z=w\).

No convexity or Runge hypothesis on \(K\) enters
Proposition~\ref{prop:affine-cartan}.  The approximated function
is analytic on all of \(X\), and its extension is entire.  This
does not assert polynomial approximation of arbitrary functions
analytic only near \(K\).  Compact support is also used in the
conductor argument: it bounds the multiplier and leaves only
finitely many conductor zeros carrying measure.  These steps do
not automatically apply to measures with noncompact support.
\end{remark}

\subsection{The algebraic conductor and finite-dimensional defects}

We retain the stronger global algebraic conclusions when \(X\)
is a reduced affine algebraic curve.  In this subsection only, put
\[
A=\mathbb C[X],\qquad B=\mathbb C[M],
\]
where \(M\) is its algebraic normalization, identified with the
analytic normalization used above.  Pullback identifies \(A\)
with a subalgebra of \(B\).

\begin{lemma}[Algebraic normalization and conductor]
\label{lem:affine-conductor}
The algebraic normalization is a finite disjoint union of smooth
affine curves, and its map to \(X\) is finite, surjective, and
proper in the analytic topology.  The singular set of \(X\) is
finite.  There is a nonzerodivisor \(c_{\mathrm{alg}}\in A\)
with
\begin{equation}\label{eq:conductor-inclusion}
c_{\mathrm{alg}}B\subseteq A.
\end{equation}
Its zero set on \(M\) is finite, and \(B/A\) is a
finite-dimensional complex vector space.
\end{lemma}

\begin{proof}
The algebraic normalization theorem states that \(B\), the integral
closure of \(A\) in its total ring of fractions, is a finite
\(A\)-module.  The corresponding map is finite, surjective, and
birational on each irreducible component
\cite{StacksNormalization}.  A normal algebraic curve over
\(\mathbb C\) is smooth
\cite{StacksRegularCurves}.  Normalization is an isomorphism
over the regular locus, and the quotient is supported at the
singular points \cite{StacksOneDimNormalization}.  The singular
locus is a proper algebraic subset of each one-dimensional component,
and is therefore finite.  The associated analytic map is the analytic
normalization; equivalently, one may use the analytic normalization
theorem and uniqueness of normalization for this identification.

For completeness, properness can also be checked directly.  Choose
finite algebra generators \(\beta_1,\ldots,\beta_m\) for
\(B\) over \(A\), realizing \(M\) as a closed algebraic subset
of \(X\times\mathbb C^m\).  Each \(\beta_j\) satisfies
a monic equation with coefficients in \(A\).  On a compact set
\(L\subset X\), those coefficients are bounded.  The elementary
root bound for a monic polynomial then bounds \(|\beta_j|\)
on \(\pi^{-1}(L)\).  Thus \(\pi^{-1}(L)\) is a closed
subset of \(L\) times a compact polydisk, and is compact.

Choose \(A\)-module generators \(b_1,\ldots,b_s\) of \(B\).
In the total ring of fractions write
\[
b_j=a_j/s_j,\qquad a_j\in A,
\quad s_j\in A\text{ a nonzerodivisor}.
\]
The product \(c_{\mathrm{alg}}=s_1\cdots s_s\) is a
nonzerodivisor and satisfies \(c_{\mathrm{alg}}b_j\in A\)
for all \(j\).  Hence \eqref{eq:conductor-inclusion} holds.
In other words,
\[
c_{\mathrm{alg}}\in
\{a\in A:aB\subseteq A\}
 =\operatorname{Ann}_A(B/A).
\]
As a nonzerodivisor, it is not identically zero on any irreducible
component.  Its zero set on a one-dimensional affine variety is
therefore finite, as is its inverse image under the finite map
\(\pi\).

The module \(B/A\) is finite over \(A\) and is annihilated
by \(c_{\mathrm{alg}}\).  The algebra
\(A/(c_{\mathrm{alg}})\) has dimension at most zero and is
a finite-dimensional complex vector space, by Noether normalization.  Consequently its finite module \(B/A\)
is finite-dimensional as well.
\end{proof}

In this algebraic setting, Proposition~\ref{prop:affine-cartan}
applied to \(X\) and to its smooth affine normalization identifies
the analytic closures with the closures of \(A\) and \(B\).
Thus Proposition~\ref{prop:conductor-density} specializes to
\[
\mathcal P^p(X,\mu)=L^p(\mu)
\quad\Longleftrightarrow\quad
\overline B^{\,L^p(\nu)}=L^p(\nu).
\]
It can also be proved directly from
\eqref{eq:conductor-inclusion}: multiplication by
\(c_{\mathrm{alg}}\), the truncation argument
\eqref{eq:conductor-range}, and finite-point polynomial
interpolation give precisely the same proof.

Choose a finite-dimensional subspace \(W\subset B\) such that
\(B=A+W\), and let
\[
H_A=\overline A^{\,L^p(\nu)},\qquad
H_B=\overline B^{\,L^p(\nu)}.
\]
The sum of a closed subspace of a Banach space and a finite-dimensional
subspace is closed.  Interpreting \(W\) as its image in \(L^p(\nu)\),
we obtain
\[
H_B=H_A+W,\qquad
\dim(H_B/H_A)\le\dim_{\mathbb C}(B/A).
\]
The algebraic dimension on the right is the sum of the local
\(\delta\)-invariants of the singular points; see
\cite{StacksOneDimNormalization}.  These conditions may remain
visible after completion, despite equivalence of density.

\begin{example}[A cusp and a surviving coefficient condition]
Consider
\[
X=\{(u,v)\in\mathbb C^2:v^2=u^3\},\qquad
\pi(t)=(t^2,t^3).
\]
Here \(A=\mathbb C[t^2,t^3]\), \(B=\mathbb C[t]\), and
\(c_{\mathrm{alg}}=t^2\).  Let \(\nu\) be normalized arc
length on the unit circle and set \(\mu=\pi_*\nu\).
The normalization is injective, so this is the selected lift.
In \(L^2(\nu)\),
\[
H_A=\overline{\operatorname{span}\{1,t^2,t^3,\ldots\}},
\qquad
H_B=\overline{\operatorname{span}\{1,t,t^2,t^3,\ldots\}}.
\]
The orthogonality of the Fourier monomials shows that \(H_A\)
has codimension one in \(H_B\), while both are proper in
\(L^2(\nu)\).  The absent linear coefficient is a local
singularity condition that survives in the analytic part of the
completion.  Thus density equivalence does not identify the two
completed spaces.
\end{example}

\begin{example}[A node and a divided atom]
Let
\[
X=\{(x,y)\in\mathbb C^2:y^2=x^2(x+1)\},\qquad
\pi(t)=(t^2-1,t(t^2-1)).
\]
The node \(s=(0,0)\) has normalization points \(1\) and \(-1\).
For \(\mu=\delta_s\), polynomial restrictions are dense in
\(L^p(\mu)=\mathbb C\).  With the divided lift
\[
\rho=\tfrac12\delta_1+\tfrac12\delta_{-1},
\]
their pullbacks instead form the diagonal subspace of
\(L^p(\rho)=\mathbb C^2\): a function on \(X\) has the
same value at both points over the node.  The normalization algebra
\(B=\mathbb C[t]\) fills all of \(\mathbb C^2\).
The diagonal defect results from assigning two independent
\(L^p\)-coordinates to one original atom.  It is not a failure
of density for \(\mu\).  The selected lift \(\nu=\delta_1\),
or \(\nu=\delta_{-1}\), preserves the one-dimensional
\(L^p\)-space, as required in
Proposition~\ref{prop:conductor-density}.  Proposition
\ref{prop:exact-abpe-transfer}, which concerns evaluation
neighborhoods rather than density equivalence, remains valid for
the divided lift as well.
\end{example}

\subsection{An analytic curve with countably many nodes}

\begin{example}\label{ex:countably-nodal-curve}
The closed reduced analytic curve
\[
X=\{(z,w)\in\mathbb C^2:w^2=\sin^2z\}
\]
has two irreducible components, the graphs \(w=\sin z\) and
\(w=-\sin z\).  They meet transversely at
\[
s_n=(n\pi,0),\qquad n\in\mathbb Z,
\]
because the zeros of \(\sin z\) are simple.  Its normalization
is \(M=\mathbb C\amalg\mathbb C\), with maps
\[
\pi_+(z)=(z,\sin z),\qquad
\pi_-(z)=(z,-\sin z).
\]
The pullback of \(\mathcal O(X)\) is exactly
\begin{equation}\label{eq:countable-node-algebra}
G=\{(f_+,f_-)\in\mathcal O(\mathbb C)\oplus
 \mathcal O(\mathbb C):
 f_+(n\pi)=f_-(n\pi)\text{ for all }n\in\mathbb Z\}.
\end{equation}
Necessity follows by evaluating at the nodes.  Conversely, if the
equalities hold, the quotient
\[
\frac{f_+(z)-f_-(z)}{\sin z}
\]
has removable singularities at all \(n\pi\), and is entire.
The entire function on \(\mathbb C^2\)
\[
F(z,w)=\frac{f_+(z)+f_-(z)}2
       +w\frac{f_+(z)-f_-(z)}{2\sin z}
\]
restricts to the prescribed pair.  This proves
\eqref{eq:countable-node-algebra} directly.

An explicit conductor is \(c(z,w)=\sin z\).  Its pullback
is \(\kappa=(\sin z,\sin z)\).  For arbitrary entire functions
\(b_+,b_-\), the entire function
\begin{equation}\label{eq:countable-node-conductor}
F_b(z,w)=\sin z\,\frac{b_+(z)+b_-(z)}2
          +w\,\frac{b_+(z)-b_-(z)}2
\end{equation}
has pullback \((\sin z\,b_+,\sin z\,b_-)\).  Thus
\(\kappa\,\mathcal O(M)\subseteq G\), exactly as in
\eqref{eq:stein-conductor-inclusion}.

The global quotient \(\mathcal O(M)/G\) is infinite-dimensional.
For each \(n\in\mathbb Z\), the removable continuation of
\[
e_n(z)=(-1)^n\frac{\sin z}{z-n\pi}
\]
is entire and satisfies \(e_n(m\pi)=\delta_{nm}\).
The classes of \((e_n,0)\) in \(\mathcal O(M)/G\) are
linearly independent: evaluation of the branch difference at the
nodes detects each coefficient of a finite linear combination.
Consequently the finite global defect of an affine algebraic curve
cannot be assumed for general analytic curves.

Every compact subset of this \(X\), however, meets only finitely
many nodes.  For every finite positive compactly supported Borel
measure, the conductor zeros relevant to the density argument are
therefore finite.  Theorem~\ref{thm:stein-dichotomy},
Corollary~\ref{thm:affine-dichotomy}, and the exact evaluation
formula \eqref{eq:exact-abpe-transfer} all apply.  The example
exhibits explicitly why local normalization and compact support,
rather than a finite-dimensional global normalization quotient,
are the ingredients of the general transfer.
\end{example}

\section{Explicit kernels on elliptic and transcendental curves}
\label{sec:elliptic}

The intrinsic argument admits a completely explicit realization in genus
one.  It also explains why the periods of the elliptic curve do not produce
an error term in the annihilator identity. We first give the elliptic
calculation, then extend its formula to curves defined by entire
functions and work out the example \(w^2=\sin z\).

Let
\[
 P(x)=4x^3-g_2x-g_3,
 \qquad g_2^3-27g_3^2\neq0,
\]
and let \(E\) be the nonsingular projective completion of
\(y^2=P(x)\).  Denote its unique point at infinity by \(O\), and put
\[
 M=E\setminus\{O\},\qquad \omega=\frac{dx}{y}.
\]
The differential \(\omega\) extends to an everywhere nonzero analytic
differential on \(E\).  At a point with \(y\neq0\), this follows by using
\(x\) as a local coordinate.  At a branch point \((e,0)\), the root
\(e\) of \(P\) is simple.  With \(t=y\) as local coordinate,
\begin{equation}\label{eq:ell-branch-coordinate}
 x=e+\frac{t^2}{P'(e)}+O(t^4),
 \qquad
 \omega=\left(\frac{2}{P'(e)}+O(t^2)\right)\dd t.
\end{equation}
In particular, the apparent denominator \(y\) does not create a zero
or a pole of \(\omega\) at a finite branch point.

The uniformization theorem for elliptic curves supplies a lattice \(\Lambda\subset\C\)
and an isomorphism
\[
 \C/\Lambda\longrightarrow E,
 \qquad
 u\longmapsto\bigl(\wp(u),\wp'(u)\bigr),
 \qquad 0\longmapsto O,
\]
under which \(\omega=du\).  Here \(\wp\) is the Weierstrass function for
\(\Lambda\), with the prescribed invariants \(g_2,g_3\); its differential
equation is \(\wp'^2=4\wp^3-g_2\wp-g_3\)
\cite[\S23.3, equation (23.3.10)]{DLMF}.  This also verifies regularity
and nonvanishing of \(\omega\) at \(O\).  The parameter \(u\) is used
globally modulo \(\Lambda\), and as an ordinary analytic coordinate only
on a sufficiently small disk.  It is not a single-valued analytic
function on \(E\).

\subsection{The algebraic kernel and its apparent singularities}

For \(q,p\in M\), define the meromorphic kernel
\begin{equation}\label{eq:ell-Q}
 Q(q,p)=\frac{y(q)+y(p)}{2\bigl(x(q)-x(p)\bigr)}.
\end{equation}
The quotient is interpreted by analytic continuation at its removable
singularities.  Its associated differential in the source variable is
\begin{equation}\label{eq:ell-differential}
 \Omega(q,p)=Q(q,p)\omega(q)
 =\frac12\left(1+\frac{y(p)}{y(q)}\right)
        \frac{dx(q)}{x(q)-x(p)}.
\end{equation}

\begin{proposition}\label{prop:ell-kernel}
The function \(Q\) is jointly analytic on
\((M\times M)\setminus\Delta\), where \(\Delta\) is the diagonal.
If \(u\) is a local primitive of \(\omega\), then on a sufficiently
small product of coordinate disks,
\begin{equation}\label{eq:ell-principal}
 Q(q,p)=\frac1{u(q)-u(p)}+H(q,p),
\end{equation}
where \(H\) is jointly analytic, including on the diagonal.
Consequently, for every fixed \(p\in M\), the differential
\(\Omega(\cdot,p)\) has a simple pole of residue \(1\) at \(p\) and
no other pole in \(M\).
\end{proposition}

\begin{proof}
Write \(q=(x,y)\) and \(p=(a,b)\), so \(y^2=P(x)\) and \(b^2=P(a)\).
Introduce the polynomial divided difference
\[
 P^{[1]}(x,a)=\frac{P(x)-P(a)}{x-a}
 =4(x^2+ax+a^2)-g_2.
\]
The identity
\((y-b)(y+b)=(x-a)P^{[1]}(x,a)\) gives two equivalent expressions:
\begin{equation}\label{eq:ell-two-expressions}
 Q(q,p)=\frac{y+b}{2(x-a)}
        =\frac{P^{[1]}(x,a)}{2(y-b)}.
\end{equation}
The first is analytic where \(x\neq a\); the second is analytic where
\(y\neq b\).  These two open sets cover the complement of the diagonal,
because distinct points of the affine curve have different coordinate
pairs.  On their overlap the expressions agree.  This proves joint
analyticity away from the diagonal, including cancellation at points on
different sheets with the same \(x\)-coordinate.

For example, if \(b\neq0\), the apparent pole at
\(q=(a,-b)\) is removable and has value
\begin{equation}\label{eq:ell-conjugate-value}
 Q((a,-b),(a,b))=-\frac{P'(a)}{4b}.
\end{equation}
When \(b=0\), the two sheets meet at \(p\), which is the genuine
diagonal pole.  Formula \eqref{eq:ell-branch-coordinate} gives
\begin{equation}\label{eq:ell-branch-pole}
 Q(q,(e,0))=\frac{y}{2(x-e)}
          =\frac{P^{[1]}(x,e)}{2y}
          =\frac{P'(e)}{2t}+O(t),
 \qquad
 \Omega(q,(e,0))=\left(\frac1t+O(t)\right)\dd t.
\end{equation}
The intermediate quotients are meromorphic identities, with removable
values taken where necessary.  Thus the residue is also \(1\) at a
branch point.

For completeness, the principal part and its remainder can be checked
jointly, without relying only on these one-variable residue calculations.
Choose an analytic coordinate \(u\) with \(du=\omega\), and write
\(s=u(q)\), \(t=u(p)\).  Where \(y(p)\neq0\), the analytic divided
difference
\[
 L_x(s,t)=\frac{x(s)-x(t)}{s-t}
\]
is nonzero near the point of the diagonal under consideration, because
\(L_x(t,t)=dx/du=y(t)\).  Therefore
\[
 Q(q,p)=\frac1{s-t}\,
        \frac{y(s)+y(t)}{2L_x(s,t)}.
\]
The last factor is jointly analytic and equals \(1\) on \(s=t\).
Subtracting \(1/(s-t)\) leaves a jointly analytic function.

At a branch point, use instead the second expression in
\eqref{eq:ell-two-expressions}.  Since differentiation of
\(y^2=P(x)\), together with \(dx/du=y\), gives
\(dy/du=P'(x)/2\), the divided difference
\[
 L_y(s,t)=\frac{y(s)-y(t)}{s-t}
\]
is nonzero near that point.  Now
\[
 Q(q,p)=\frac1{s-t}\,
        \frac{P^{[1]}(x(s),x(t))}{2L_y(s,t)}.
\]
Again the analytic factor equals \(1\) on the diagonal.  This proves
\eqref{eq:ell-principal} at all finite points.
\end{proof}

\subsection{Uniformization, periods, and the deleted point}

Let \(q\) and \(p\) have uniformizing parameters \(u\) and \(v\).
The addition theorem for the Weierstrass zeta function, together with
\(\zeta'=-\wp\), gives
\begin{equation}\label{eq:ell-zeta}
 \boxed{\quad
 Q(q,p)=\zeta(u-v)-\zeta(u)+\zeta(v).
 \quad}
\end{equation}
Indeed, substitute \(-v\) for the second argument in the addition
formula for \(\zeta\), and use the parity of \(\wp\) and \(\wp'\).
The exact formulas are \cite[equations (23.10.2) and (23.2.7)]{DLMF}.

For every period \(\lambda\in\Lambda\), there is a constant
\(\eta_\lambda\) such that
\[
 \zeta(w+\lambda)=\zeta(w)+\eta_\lambda;
\]
see \cite[equation (23.2.11)]{DLMF}, whose generators are written as
\(2\omega_j\).  The right side of \eqref{eq:ell-zeta} is unchanged
under either \(u\mapsto u+\lambda\) or \(v\mapsto v+\lambda\).
For the second change, the term \(\zeta(u-v)\) changes by
\(-\eta_\lambda\) and \(\zeta(v)\) changes by \(+\eta_\lambda\).
Thus the expression descends in both variables to the elliptic curve.
The term \(+\zeta(v)\) is what makes the parameter dependence
single-valued as well as the source dependence.

The Laurent expansions
\[
 \wp(u)=u^{-2}+O(u^2),\qquad
 \wp'(u)=-2u^{-3}+O(u),\qquad
 \zeta(u)=u^{-1}+O(u^3)
\]
are recorded in \cite[equations (23.9.2)--(23.9.4)]{DLMF}.
For a fixed finite \(p\), they yield
\begin{equation}\label{eq:ell-infinity-source}
 Q(q,p)=-\frac1u-u\,x(p)+O(u^2),
 \qquad q\longrightarrow O.
\end{equation}
Consequently \(\Omega(\cdot,p)\), viewed on the compact curve \(E\),
has residue \(-1\) at \(O\).  Together with its residue \(+1\) at
\(p\), this is consistent with the global residue theorem.
For fixed finite \(q\), the corresponding parameter expansion is
\begin{equation}\label{eq:ell-infinity-parameter}
 Q(q,p)=\frac1v+v\,x(q)+O(v^2),
 \qquad p\longrightarrow O.
\end{equation}
These poles lie at the deleted point.  They cause no difficulty for
compact source sets and evaluation disks contained in \(M\).

The periods of the differential \(\Omega(\cdot,p)\) need not vanish.
The proof of mean approximation uses its global analytic dependence
away from the diagonal and its local principal part; it does not
require a differential normalized to have zero periods.  In particular,
no period correction is required in \eqref{eq:ell-Q} or in the exact
annihilator identity below.

More generally, fix a point \(a_0\in E\), with a lift
\(\alpha\in\C\).  On \(E\setminus\{a_0\}\), the translated kernel is
\begin{equation}\label{eq:ell-translated}
 Q_{a_0}(q,p)
 =\zeta(u-v)-\zeta(u-\alpha)+\zeta(v-\alpha).
\end{equation}
Quasi-periodicity shows that this is independent of the lifts of
\(q,p,a_0\).  It has only the diagonal pole on
\((E\setminus\{a_0\})^2\).  Thus if \(S\subset E\) is any nonempty
finite set, one may choose \(a_0\in S\) and restrict this kernel to
\((E\setminus S)^2\).  The same construction works on any proper
open subset \(U\subset E\), by choosing \(a_0\notin U\).
This restriction concerns the intrinsic algebra \(\OO(U)\).
The polynomial coordinate algebra used below belongs to the specified
affine model \(M=E\setminus\{O\}\).

\subsection{The compact-source estimates in elliptic coordinates}

Set
\[
 dA_\omega=\frac{i}{2}\omega\wedge\overline\omega.
\]
This is a smooth positive area form, including at branch points.  In a
local primitive \(u\) of \(\omega\), it is ordinary planar area.
For a finite complex measure \(\nu\) supported on \(K\Subset M\),
write
\[
 T_E\nu(p)=\int_K Q(q,p)\dd\nu(q)
\]
where the singular absolute potential is finite.  As in Section~\ref{sec:kernel},
assign the value \(+\infty\) to \(|Q|\) on the diagonal when forming
that positive potential.  This automatically excludes every atom of
\(|\nu|\) from its finite-potential set.

Choose nested coordinate disks \(V\Subset W\Subset M\), a local
primitive \(u\) of \(\omega\) injective on a neighborhood of
\(\overline W\), and a cutoff \(\chi\in C_c^\infty(W)\),
\(0\leq\chi\leq1\), equal to \(1\) on a neighborhood of
\(\overline V\), with \eqref{eq:ell-principal} valid on a neighborhood
of \(\overline W\times\overline W\).  Splitting
\[
 Q(q,p)=\frac{\chi(q)}{u(q)-u(p)}+R(q,p)
\]
as in \eqref{eq:kernel-split}, and repeating the proof of
Lemma~\ref{lem:local} word for word, gives
\(\sup_{q\in K,\ p\in V}|R(q,p)|\leq B_K<\infty\), uniform bounds for
the target derivatives of \(R\) on smaller compact disks, and, for
every disk \(\overline{B(c,r)}\subset u(V)\) with
\(D_r=u^{-1}(B(c,r))\),
\begin{equation}\label{eq:ell-area-bound}
 \sup_{q\in K}\int_{D_r}|Q(q,p)|\dd A_\omega(p)
 \leq 2\pi r+B_K\pi r^2.
\end{equation}
The Tonelli theorem shows that the singular absolute potential is
finite area-almost everywhere, and that
\(T_E\nu\in L^1_{\mathrm{loc}}\).  With \(\eta=u_*(\chi\nu)\), one has
on \(V\)
\begin{equation}\label{eq:ell-local-transform}
 T_E\nu(p)=\CC\eta(u(p))+h(p),
 \qquad h(p)=\int_KR(q,p)\dd\nu(q),
\end{equation}
with \(h\) analytic, and consequently, in the coordinate \(u\),
\begin{equation}\label{eq:ell-dbar}
 \partial_{\bar u}\bigl[(T_E\nu)\circ u^{-1}\bigr]
 =-\pi\,u_*(\nu|_V).
\end{equation}
In particular, \(T_E\nu=0\) area-almost everywhere implies \(\nu=0\).
For a measure \(\nu\) annihilating \(\OO(M)\), the identity
\[
 T_E(f\nu)=f\,T_E\nu
\]
holds on the common full-area finite-potential set, by removing the
diagonal singularity of \((f(q)-f(p))Q(q,p)\) exactly as in
Lemma~\ref{lem:annihilator}; and \eqref{eq:ell-area-bound} is uniform
over the measures \(f\nu\), whose supports all lie in \(K\).  These
are precisely the inputs of the proof of Theorem~\ref{thm:main}.

\begin{remark}[Relation to a noncritical global coordinate]
Let \(Z\) be a noncritical analytic function on \(M\), supplied by the
Gunning--Narasimhan theorem, and set
\[
 b(p)=\frac{\omega(p)}{dZ(p)}.
\]
This ratio is an everywhere nonzero analytic function.  The kernel
\(b(p)Q(q,p)\) has principal part \(1/(Z(q)-Z(p))\), with a jointly
analytic remainder.  Thus it is a valid choice of the kernel used in
Section~\ref{sec:kernel}.  If \(Q_Z\) is any other kernel with that principal part,
then \(Q_Z(q,p)-b(p)Q(q,p)\) is analytic on \(M\times M\).  For a
measure annihilating \(\OO(M)\), integration in the source variable
therefore gives
\[
 T_Z\nu=b\,T_E\nu,
 \qquad (T_Z\nu)\,dZ=(T_E\nu)\,\omega.
\]
This comparison does not require \(\omega\) to have a single-valued
primitive on all of \(M\).
\end{remark}

\subsection{Polynomial approximation and an explicit divided difference}

The affine coordinate algebra is
\[
 A_E=\C[x,y]/(y^2-P(x)).
\]
Every element has a unique normal form
\begin{equation}\label{eq:ell-normal-form}
 f(x,y)=A(x)+yB(x),\qquad A,B\in\C[x],
\end{equation}
by division by the monic polynomial \(y^2-P(x)\) in the variable \(y\).
For any polynomial \(C\), let
\[
 C^{[1]}(x,a)=\frac{C(x)-C(a)}{x-a},
\]
with its polynomial value also used at \(x=a\).

\begin{proposition}[Polynomial divided-difference identity]
\label{prop:ell-divided-difference}
If \(p=(a,b)\in M\), \(q=(x,y)\in M\), and
\(f=A(x)+yB(x)\), then the removable continuation of
\((f(q)-f(p))Q(q,p)\) is the following element of \(A_E\):
\begin{equation}\label{eq:ell-polynomial-identity}
 \boxed{\begin{aligned}
 (f(q)-f(p))Q(q,p)
 &=\frac{y+b}{2}
       \bigl[A^{[1]}(x,a)+bB^{[1]}(x,a)\bigr]\\
 &\quad+\frac{P^{[1]}(x,a)}{2}B(x).
 \end{aligned}}
\end{equation}
\end{proposition}

\begin{proof}
Write
\[
 f(q)-f(p)
 =A(x)-A(a)+(y-b)B(x)+b\bigl(B(x)-B(a)\bigr).
\]
Multiply by \((y+b)/(2(x-a))\), and replace
\((y-b)(y+b)\) by \(P(x)-P(a)\).  This gives
\eqref{eq:ell-polynomial-identity} wherever \(x\neq a\), and hence
everywhere by continuation.  Every term on the right is polynomial in
the source coordinates.  In particular, the identity remains valid at
branch points and at removable points on the other sheet.
\end{proof}

For example,
\[
 (x-a)Q(q,p)=\frac{y+b}{2},\qquad
 (y-b)Q(q,p)=2(x^2+ax+a^2)-\frac{g_2}{2}.
\]
Thus a measure annihilating \(A_E\) already gives the exact
transform identity for every polynomial approximant, without first
enlarging the annihilated algebra to \(\OO(M)\).

\begin{corollary}\label{cor:ell-polynomial-density}
Let \(\mu\) be any finite positive Borel measure with compact support
in \(M\), and let \(1\leq s<\infty\).  Put
\[
 \mathcal P^s(M,\mu)
 =\overline{A_E}^{\,L^s(\mu)}.
\]
Then
\[
 \mathcal P^s(M,\mu)\neq L^s(\mu)
 \quad\Longleftrightarrow\quad
 A_E\text{ has a nonempty open set of analytic bounded
 point evaluations.}
\]
The evaluation bound is locally uniform on a coordinate disk.  If
\(\mathcal P^s(M,\mu)=L^s(\mu)\), the individual bounded point
evaluations are exactly the atoms of \(\mu\); the evaluation at an
atom \(a\) has norm \(\mu(\{a\})^{-1/s}\).  In particular,
atomlessness is unnecessary
for the analytic-evaluation dichotomy.
\end{corollary}

\begin{proof}
Since \(M\subset\C^2\) is a closed nonsingular analytic curve,
Proposition~\ref{prop:affine-cartan} applies: every \(f\in\OO(M)\)
extends to an entire function on \(\C^2\), whose Taylor polynomials
converge uniformly on compact subsets.  Hence \(A_E\) is dense in
\(\OO(M)\) for uniform convergence on compact sets, and
\[
 \mathcal P^s(M,\mu)=\AP^s(M,\mu).
\]
The evaluation sets agree as well: approximate an analytic function
uniformly on the union of \(\supp\mu\) with the closure of a
relatively compact evaluation disk, or with an evaluation point, and
pass to the limit in the evaluation inequality; the reverse
implications hold because \(A_E\subset\OO(M)\).  The assertions now
follow from Theorem~\ref{thm:main}.  Alternatively,
\eqref{eq:ell-dbar}, \eqref{eq:ell-polynomial-identity}, and
\eqref{eq:ell-area-bound} allow the argument of
Section~\ref{sec:intrinsic} to run directly at the polynomial level,
with an annihilator \(g\in L^{s'}(\mu)\) of \(A_E\), without first
enlarging the annihilated algebra.
\end{proof}

\begin{remark}[Classical kernels in higher genus]
The same algebraic kernel \eqref{eq:ell-Q}, with the same differential
\(dx/y\), works on every nonsingular affine hyperelliptic curve
\(y^2=P(x)\) with \(P\) squarefree and \(\deg P\geq3\).  The cancellation and local
principal-part arguments above are unchanged; the points at infinity
are omitted from the affine surface.

More generally, this is a specialization of the classical Weierstrass
kernel for a nonsingular affine plane curve \(F(x,y)=0\).
The differential
\[
 \omega_F=\frac{dx}{F_y}=-\frac{dy}{F_x}
\]
is analytic and nonzero on the affine curve.  For \(p=(a,b)\), set
\[
 A_p(x,y)=\frac{F(a,y)-F(a,b)}{y-b},\qquad
 B_p(x,y)=\frac{F(x,y)-F(a,y)}{x-a}.
\]
Both are polynomials.  On the curve,
\((y-b)A_p+(x-a)B_p=0\), so
\[
 Q_F(q,p)=\frac{A_p(q)}{x-a}=-\frac{B_p(q)}{y-b}
\]
is jointly analytic off the diagonal.  The two expressions cover that
complement, and the conditions \(F_y\neq0\) or \(F_x\neq0\) give its
principal part relative to a local primitive of \(\omega_F\).
The associated differential \(Q_F(q,p)\omega_F(q)\) is the classical
formula reviewed in \cite[\S3, equation (3.3)]{Ferrari}.
For \(F=y^2-P(x)\), one has \(\omega_F=dx/(2y)\) and
\(Q_F=(y+b)/(x-a)\); their product is exactly
\eqref{eq:ell-differential}.  Thus the factor \(1/2\) in
\eqref{eq:ell-Q} records the chosen normalization \(\omega=dx/y\).
These explicit kernels are classical; the mean-approximation conclusion
uses the analytic-capacity argument of Section~\ref{sec:intrinsic}.
\end{remark}

\subsection{Entire defining functions and a transcendental double cover}
\label{subsec:transcendental-kernel}

The kernel calculation also applies when the defining function is
entire rather than polynomial.  This gives an explicit example in the
closed analytic-curve setting, with no restriction on the genus.
Let \(\varphi\in\OO(\C)\) be nonzero, and suppose that every zero of
\(\varphi\) is simple.  Define
\begin{equation}\label{eq:entire-cover}
 X_\varphi=\{(z,w)\in\C^2:w^2=\varphi(z)\},
 \qquad \rho(z,w)=z,
 \qquad \omega_\varphi=\frac{dz}{w}.
\end{equation}
The zero set \(X_\varphi\) is closed.  It is nonsingular, since the
two derivatives of \(w^2-\varphi(z)\), namely
\(-\varphi'(z)\) and \(2w\), cannot vanish simultaneously on it.
The map \(\rho\) is proper: if \(L\subset\C\) is compact, then
\(\rho^{-1}(L)\) is closed and both its coordinates are bounded, because
\(|w|^2=|\varphi(z)|\).  Its fibers have two points away from the zeros
of \(\varphi\), and one point over a zero.

Every connected component of \(X_\varphi\) is a noncompact Riemann
surface, and there are at most two components.  Indeed, the restriction
of \(\rho\) to a component is nonconstant and open, and it is proper
because that component is closed in \(X_\varphi\).  Its image is
therefore both open and closed in \(\C\), and equals \(\C\).
A fiber over a point \(a\) with \(\varphi(a)\neq0\) then shows that at most
two components are possible.  The intrinsic theorem can consequently
be applied componentwise, as in
\eqref{eq:intrinsic-finite-components}.

At a point with \(w\neq0\), the coordinate \(z\) shows that
\(\omega_\varphi\) is analytic and nonzero.  At a branch point
\(p=(a,0)\), set \(t=w\).  The inverse function theorem applied to
\(\varphi\) at its simple zero gives
\begin{equation}\label{eq:entire-branch-coordinate}
 z=a+\frac{t^2}{\varphi'(a)}+O(t^4),
 \qquad
 \omega_\varphi=
 \left(\frac{2}{\varphi'(a)}+O(t^2)\right)\dd t.
\end{equation}
Thus \(\omega_\varphi\) is an everywhere nonzero analytic differential
on \(X_\varphi\), including at all branch points.

For an entire function \(C\), write
\[
 C^{[1]}(z,a)=
 \begin{cases}
 \displaystyle\frac{C(z)-C(a)}{z-a},&z\neq a,\\[5pt]
 C'(a),&z=a.
 \end{cases}
\]
This is jointly entire in \((z,a)\).  For example, the identity
\[
 C^{[1]}(z,a)=\int_0^1 C'\bigl(a+t(z-a)\bigr)\dd t
\]
proves joint analyticity, by differentiating under the integral on
compact subsets.

\begin{proposition}[An explicit analytic kernel]
\label{prop:entire-kernel}
For \(q=(z,w)\), \(p=(a,b)\) in \(X_\varphi\), the expressions
\begin{equation}\label{eq:entire-kernel}
 Q_\varphi(q,p)
 =\frac{w+b}{2(z-a)}
 =\frac{\varphi^{[1]}(z,a)}{2(w-b)}
\end{equation}
define a jointly analytic function off the diagonal.  In a sufficiently
small coordinate disk, with \(du=\omega_\varphi\), it has the form
\begin{equation}\label{eq:entire-principal}
 Q_\varphi(q,p)=\frac1{u(q)-u(p)}+H_\varphi(q,p),
\end{equation}
where \(H_\varphi\) is jointly analytic across the diagonal.
For a fixed \(p\), the differential
\(Q_\varphi(q,p)\omega_\varphi(q)\) has residue \(1\) at \(q=p\)
and no other pole on \(X_\varphi\).
\end{proposition}

\begin{proof}
The equation of the curve gives
\[
 (w-b)(w+b)=\varphi(z)-\varphi(a)
           =(z-a)\varphi^{[1]}(z,a).
\]
The first expression in \eqref{eq:entire-kernel} is analytic where
\(z\neq a\), the second where \(w\neq b\), and they agree on the
overlap.  These open sets cover the complement of the diagonal.
In particular, when \(b\neq0\), the apparent pole on the other sheet
is removable, with value
\[
 Q_\varphi((a,-b),(a,b))=-\frac{\varphi'(a)}{4b}.
\]
At a branch point \(p=(a,0)\), formula
\eqref{eq:entire-branch-coordinate} instead gives
\begin{equation}\label{eq:entire-branch-kernel}
 Q_\varphi(q,p)=\frac{\varphi'(a)}{2t}+O(t),
 \qquad
 Q_\varphi(q,p)\omega_\varphi(q)
 =\left(\frac1t+O(t)\right)\dd t.
\end{equation}

To verify the joint remainder, let \(s=u(q)\), \(t=u(p)\).
The identities
\[
 \frac{dz}{du}=w,
 \qquad \frac{dw}{du}=\frac{\varphi'(z)}2
\]
hold everywhere, with the second obtained first where \(w\neq0\)
and then continued analytically.  Near a nonbranch point the analytic
divided difference
\[
 L_z(s,t)=\frac{z(s)-z(t)}{s-t}
\]
is nonzero, and
\[
 Q_\varphi(q,p)=\frac1{s-t}
     \frac{w(s)+w(t)}{2L_z(s,t)}.
\]
The last factor is jointly analytic and equals \(1\) on the diagonal.
Its difference from \(1\) is divisible by \(s-t\) in the local
analytic ring, which gives \eqref{eq:entire-principal}.
Near a branch point use instead
\[
 L_w(s,t)=\frac{w(s)-w(t)}{s-t},\qquad
 Q_\varphi(q,p)=\frac1{s-t}
   \frac{\varphi^{[1]}(z(s),z(t))}{2L_w(s,t)}.
\]
Here \(L_w\) is nonzero because \(\varphi'(a)\neq0\), and the last
factor again equals \(1\) on the diagonal.  This proves the same
joint extension at the branch point and completes the proof.
\end{proof}

\paragraph{Compact-source estimates.}
Let \(K\Subset X_\varphi\).  No growth assumption on \(\varphi\) at
the ends of the curve is needed for a compact source: exactly as in
Lemma~\ref{lem:local} and in the elliptic case, nested coordinate
disks \(V\Subset W\Subset X_\varphi\), a primitive \(u\) of
\(\omega_\varphi\) injective near \(\overline W\), and a cutoff
\(\chi\in C_c^\infty(W)\) equal to \(1\) near \(\overline V\) split
\(Q_\varphi(q,p)\) into \(\chi(q)/(u(q)-u(p))\) plus a remainder
\(R_\varphi\) with
\(\sup_{q\in K,\ p\in V}|R_\varphi(q,p)|\leq B_K<\infty\) and
uniformly bounded target derivatives.  With
\(dA_{\omega_\varphi}=(i/2)\,\omega_\varphi\wedge
\overline{\omega_\varphi}\), it follows that, for
\(\overline{B(c,r)}\subset u(V)\) and \(D_r=u^{-1}(B(c,r))\),
\begin{equation}\label{eq:entire-area-bound}
 \sup_{q\in K}\int_{D_r}|Q_\varphi(q,p)|\dd A_{\omega_\varphi}(p)
 \leq 2\pi r+B_K\pi r^2.
\end{equation}
For a finite complex measure \(\nu\) supported on \(K\), define
\[
 T_\varphi\nu(p)=\int_K Q_\varphi(q,p)\dd\nu(q)
\]
on the set \(\Omega_{\nu,\varphi}\) where the singular absolute
potential is finite, with \(|Q_\varphi|=+\infty\) on the diagonal as
in Section~\ref{sec:kernel}; the Tonelli theorem and
\eqref{eq:entire-area-bound} show that \(\Omega_{\nu,\varphi}\) has
full area, that \(T_\varphi\nu\in L^1_{\mathrm{loc}}\), and that
\(\Omega_{\nu,\varphi}\) excludes every atom of \(|\nu|\).
Localization with \(\eta=u_*(\chi\nu)\) gives
\(T_\varphi\nu=\CC\eta\circ u+h\) on \(V\), with \(h\) analytic, and
therefore
\begin{equation}\label{eq:entire-dbar}
 \partial_{\bar u}\bigl[(T_\varphi\nu)\circ u^{-1}\bigr]
 =-\pi\,u_*(\nu|_V).
\end{equation}
In particular, \(T_\varphi\nu=0\) area-almost everywhere implies
\(\nu=0\).

\begin{proposition}[Entire normal form and divided differences]
\label{prop:entire-normal-form}
Every \(f\in\OO(X_\varphi)\) has a unique representation
\begin{equation}\label{eq:entire-normal-form}
 f(z,w)=A(z)+wB(z),\qquad A,B\in\OO(\C).
\end{equation}
For \(p=(a,b)\) and \(q=(z,w)\), its exact divided-difference identity
is
\begin{equation}\label{eq:entire-divided-difference}
 \boxed{\begin{aligned}
 (f(q)-f(p))Q_\varphi(q,p)
 &=\frac{w+b}{2}
       \bigl[A^{[1]}(z,a)+bB^{[1]}(z,a)\bigr]\\
 &\quad+\frac{\varphi^{[1]}(z,a)}2B(z).
 \end{aligned}}
\end{equation}
The right side is the restriction of an entire function of the source
coordinates \((z,w)\), and supplies the removable value on the diagonal.
\end{proposition}

\begin{proof}
Let \(\iota(z,w)=(z,-w)\).  Away from the zeros of \(\varphi\), set
\[
 A(z)=\frac{f(z,w)+f(z,-w)}2,
 \qquad
 B(z)=\frac{f(z,w)-f(z,-w)}{2w}.
\]
Both expressions are independent of the choice of sheet and are
analytic in \(z\), by choosing a local analytic square root of
\(\varphi\).  It remains to extend them across its zeros.

At a simple zero \(a\), let \(t=w\) and write
\(z=\psi(t^2)\), where \(\psi\) is the local inverse of
\(\varphi\) with \(\psi(0)=a\).  The analytic function
\(f(\psi(t^2),t)\) has a convergent expansion \(\sum_{n\geq0}c_nt^n\).
Its even part and its odd part divided by \(t\) are respectively
\[
 \sum_{k\geq0}c_{2k}t^{2k},\qquad
 \sum_{k\geq0}c_{2k+1}t^{2k}.
\]
Replacing \(t^2\) by \(\varphi(z)\) gives analytic extensions of
\(A\) and \(B\) near \(a\).  All zeros are isolated, so these
extensions give entire functions on \(\C\).
The defining formulas prove \eqref{eq:entire-normal-form}.  If
\(A(z)+wB(z)=0\) on both sheets, then \(A=B=0\) wherever
\(\varphi\neq0\), and hence everywhere by the identity theorem.
This proves uniqueness, including when the curve has two components.

Finally, write
\[
 f(q)-f(p)=A(z)-A(a)+(w-b)B(z)+b\bigl(B(z)-B(a)\bigr),
\]
multiply by \((w+b)/(2(z-a))\), and use
\((w-b)(w+b)=\varphi(z)-\varphi(a)\).
This proves \eqref{eq:entire-divided-difference} where \(z\neq a\).
Its right side is entire in \((z,w)\), so it also gives the continued
identity at the other-sheet removable points and on the diagonal.
\end{proof}

If a finite compactly supported measure \(\nu\) annihilates
\(\OO(X_\varphi)\), integration of
\eqref{eq:entire-divided-difference} gives
\begin{equation}\label{eq:entire-annihilator}
 T_\varphi(f\nu)(p)=f(p)T_\varphi\nu(p),
 \qquad p\in\Omega_{\nu,\varphi},\quad f\in\OO(X_\varphi).
\end{equation}
Every such \(f\) is bounded on \(K\), so both transforms converge
absolutely on the same set \(\Omega_{\nu,\varphi}\).  This set excludes
the atoms of \(\nu\), which justifies using the removable diagonal
value in the integrated identity.

Since \(X_\varphi\) is closed analytic in \(\C^2\),
Proposition~\ref{prop:affine-cartan} applies, and the normal form
makes the extension explicit: \(A(z)+wB(z)\) is entire on \(\C^2\),
and if \(A_n,B_n\) are Taylor polynomials, then \(A_n(z)+wB_n(z)\)
converges to \(f\) uniformly on every compact subset of
\(X_\varphi\).  Consequently, for each finite compactly supported
\(\mu\) and \(1\leq s<\infty\), polynomial restrictions, ambient
entire-function restrictions, and \(\OO(X_\varphi)\) have the same
\(L^s(\mu)\)-closure, the same evaluation inequalities, and the same
compactly supported annihilating measures.

\begin{corollary}\label{cor:entire-cover-density}
Let \(\mu\) be a finite positive Borel measure with compact support
in \(X_\varphi\), and let \(1\leq s<\infty\).  Then
\[
 \overline{\C[z,w]|_{X_\varphi}}^{\,L^s(\mu)}\neq L^s(\mu)
 \quad\Longleftrightarrow\quad
 \operatorname{abpe}^{\mathrm{pol}}_s(X_\varphi,\mu)\neq\varnothing.
\]
Under density, the individual bounded evaluations are exactly the
atoms; the evaluation at an atom \(a\) has norm
\(\mu(\{a\})^{-1/s}\).  These assertions also hold
for the ambient entire-function restrictions and for
\(\OO(X_\varphi)\).
\end{corollary}

\begin{proof}
The equality of closures and evaluation inequalities was proved above.
Apply Theorem~\ref{thm:main} to each connected component of
\(X_\varphi\), using \eqref{eq:intrinsic-finite-components} if there
are two.  A proper closure occurs on at least one component, where the
intrinsic theorem supplies a coordinate disk with a uniform evaluation
bound.  Its component norm is at most the full \(L^s(\mu)\)-norm,
so the same bound applies on the whole curve.  Under density, the
componentwise converse identifies evaluations precisely with atoms;
a component of zero measure has none.  This proves all the assertions.
\end{proof}

\subsection{The sine curve: infinitely many branch points and infinite genus}
\label{subsec:sine-curve}

Take
\begin{equation}\label{eq:sine-curve}
 X_{\sin}=\{(z,w)\in\C^2:w^2=\sin z\}.
\end{equation}
The zeros of \(\sin z\) are \(a=n\pi\), \(n\in\mathbb Z\), and
\(\cos(n\pi)=(-1)^n\neq0\).  Thus the curve is smooth and closed,
and \(\rho\) has a simple branch point at each \((n\pi,0)\).
The kernel and the entire divided difference of the defining function are
\begin{equation}\label{eq:sine-kernel}
 Q_{\sin}((z,w),(a,b))
 =\frac{w+b}{2(z-a)},\qquad
 (\sin)^{[1]}(z,a)
 =\cos\!\left(\frac{z+a}{2}\right)
   \operatorname{sinc}\!\left(\frac{z-a}{2}\right),
\end{equation}
where \(\operatorname{sinc}\xi=\sin\xi/\xi\) for \(\xi\neq0\)
and \(\operatorname{sinc}0=1\).  The second expression is jointly
entire.  Accordingly,
\[
 Q_{\sin}((z,w),(a,b))
 =\frac{\cos((z+a)/2)\operatorname{sinc}((z-a)/2)}{2(w-b)}
\]
where \(w\neq b\), which verifies the other-sheet cancellation
explicitly.

At \(a=n\pi\), let \(\epsilon=(-1)^n\) and \(t=w\).
The local equation can be solved as
\[
 z=a+\epsilon\arcsin(t^2)
   =a+\epsilon t^2+O(t^6).
\]
With the analytic branch of the square root equal to \(1\) at zero,
\begin{equation}\label{eq:sine-branch-calculation}
 \omega_{\sin}=\frac{2\epsilon}{\sqrt{1-t^4}}\dd t
              =\bigl(2\epsilon+O(t^4)\bigr)\dd t,
 \qquad
 Q_{\sin}(q,(a,0))=\frac{\epsilon}{2t}+O(t^3).
\end{equation}
Their product is \((t^{-1}+O(t^3))\dd t\), so the residue is
\(1\) at every one of the infinitely many branch points.

The topology can also be verified directly.  For \(m\geq1\), let
\[
 D_m=\{z:|z-\pi/2|<m\pi\},\qquad
 Y_m=\rho^{-1}(\overline{D_m}).
\]
The disk contains exactly the \(2m\) zeros
\(n\pi\), \(-m+1\leq n\leq m\), and none lies on its boundary.
Properness of \(\rho\) makes \(Y_m\) a compact bordered Riemann
surface.  It is connected: continuation around a single simple branch
value interchanges the two sheets, and hence the double cover of the
punctured disk is connected.  Its boundary has two components.  Indeed,
continuation around the boundary interchanges the sheets once for each
of the \(2m\) branch values, so its total monodromy is the identity;
the resulting unramified double cover of the boundary circle is the
disjoint union of two circles.

The Riemann--Hurwitz formula for this branched double cover gives
\[
 \chi(Y_m)=2\chi(\overline{D_m})-2m=2-2m.
\]
This Euler-characteristic formula also follows by triangulating the
disk with its branch values among the vertices: every edge and face
has two lifts, every nonbranch vertex has two lifts, and each branch
vertex has one.  If \(g_m\) is the genus, the two boundary components
give \(\chi(Y_m)=2-2g_m-2\), and therefore
\[
 g_m=m-1.
\]
These compact surfaces exhaust \(X_{\sin}\).  The curve is consequently
connected and has infinite genus.  Nevertheless, for every finite
positive compactly supported measure on it, including measures with
atoms, Corollary~\ref{cor:entire-cover-density} gives the polynomial
and analytic bounded-evaluation dichotomy for every \(1\leq s<\infty\).
The kernel estimates depend on the compact source and the local
evaluation disk, so the unbounded genus of this exhaustion introduces
no further condition.

\section{The fixed-domain hypothesis and rational approximation}\label{sec:fixed-domain}

The intrinsic theorem concerns the single algebra
\[
  \mathcal O(M),\qquad K=\operatorname{supp}\mu\Subset M,
\]
on one fixed open Riemann surface \(M\).  Every function in this algebra
is analytic on every coordinate disk whose closure is compactly contained
in \(M\).  This common domain is an essential hypothesis of the proof.
It must be distinguished from the condition that each approximating
function is analytic on some neighborhood of \(K\), with that
neighborhood allowed to depend on the function.

\subsection{Rational approximation and the local norming estimate}

For a compact set \(K\subset\mathbb C\), let
\[
  \operatorname{Rat}(K)=
  \{r:r\text{ is rational and has no finite pole on }K\},
  \qquad
  R^p(K,\mu)=
  \overline{\operatorname{Rat}(K)|_K}^{\,L^p(\mu)}.
\]
Here \(\mu\) is a finite positive Borel measure supported on \(K\),
and \(1\leq p<\infty\).  A bounded point evaluation for this rational
algebra is a point \(a\in K\) for which
\[
  |r(a)|\leq C_a\|r\|_{L^p(\mu)}
  \qquad\bigl(r\in\operatorname{Rat}(K)\bigr).
\]
An analytic bounded point evaluation is a point having an open
neighborhood \(U\subset K\) on which one such constant works
simultaneously for every point of \(U\).  In particular,
\begin{equation}\label{eq:fd-rational-abpe-interior}
  \operatorname{abpe}_p(K,\mu)\subset\operatorname{int}K.
\end{equation}
Analytic bounded point evaluations for \(R^p(K,\mu)\) were studied
systematically by Conway and Elias \cite{ConwayElias}.
The restriction to \(K\) in the definition of a bounded point
evaluation reflects the common domain of all members of
\(\operatorname{Rat}(K)\).  It is not an artificial obstruction:
if \(a\notin K\), choose \(b_n\to a\), \(b_n\ne a\), with
\(b_n\notin K\), and put \(r_n(z)=(z-b_n)^{-1}\).  The
\(L^p(\mu)\)-norms of these functions remain bounded, whereas
\(|r_n(a)|\to\infty\).  Thus even the rational functions that are
regular at \(a\) cannot satisfy a bounded evaluation inequality there.

The Aleman--Richter--Sundberg norming estimate, after translation,
scaling, and passage from polynomials by uniform Taylor approximation,
says that there are absolute constants \(\varepsilon_0>0\) and
\(C_0<\infty\) such that
\begin{equation}\label{eq:fd-local-norming}
  \sup_{b\in B(a,r/2)}|f(b)|
  \leq \frac{4C_0}{\pi r^2}
       \int_{B(a,r)\setminus E}|f|\,dA
\end{equation}
whenever \(E\subset\overline{B(a,r)}\) is a Borel set with
\(\gamma(E)<\varepsilon_0r/2\) and \(f\) is analytic on a
neighborhood of \(\overline{B(a,r)}\).  The polynomial statement is
\cite[Lemma B, p.~458]{ARS}; the uniform estimate on the half disk is
\cite[Lemma 3]{Yang}.  The passage to analytic functions uses the
analyticity on the entire closed disk, not just on its complement of
\(E\).

For \(\mathcal O(M)\), the disk in
\eqref{eq:fd-local-norming} is chosen once in a coordinate chart of
\(M\), and every approximating function satisfies its analyticity
hypothesis.  For \(\operatorname{Rat}(K)\), allowed poles can occur
in \(B(a,r)\setminus K\).  Such functions need not satisfy that
hypothesis.  Removing the pole locations from the area integral does
not repair it: the estimate still requires analyticity on the disk.
Consequently, the obstruction is at the use of the local norming
estimate.  The annihilator identity for the Cauchy transform and the
capacitary continuity estimate do not by themselves supply the missing
common domain of analyticity.

\subsection{An explicit atomless counterexample for rational approximation}

\begin{proposition}\label{prop:fd-swiss-cheese}
There are a compact set \(K\subset\overline{\mathbb D}\) with
empty interior and positive area, and a finite atomless positive Borel
measure \(\mu\) with \(\operatorname{supp}\mu=K\), such that
\[
  R^p(K,\mu)\ne L^p(\mu),\qquad
  \operatorname{abpe}_p(K,\mu)=\varnothing
  \quad\text{for every }1\leq p<\infty.
\]
The measure \(\mu\) is the sum of arclength measures on the outer
circle and the circles bounding the deleted disks.
\end{proposition}

\begin{proof}
Let \((B_n)_{n\geq1}\) be a countable basis of open disks for
\(\mathbb D\), each with closure contained in \(\mathbb D\).
We choose open disks recursively.  At stage \(n\), if \(B_n\)
already meets a previously chosen open disk, choose nothing.  Otherwise
choose an open disk with closure contained in \(B_n\), disjoint
from all previously chosen closed disks, and with radius less than
\(2^{-n-2}\).  This is possible: at that stage there are only
finitely many previous disks, \(B_n\) meets none of their interiors,
and their boundary circles cannot contain an open disk.

Enumerate the disks actually chosen as
\[
  D_j=B(a_j,r_j),\qquad j\geq1.
\]
Their closures are pairwise disjoint and contained in \(\mathbb D\),
and
\begin{equation}\label{eq:fd-hole-radii}
  \sum_{j\geq1}r_j<\frac14.
\end{equation}
Every basis disk meets their union, so the union is dense in
\(\mathbb D\).  Set
\[
  K=\overline{\mathbb D}\setminus\bigcup_{j\geq1}D_j,
  \qquad
  \Gamma=\partial\mathbb D\cup\bigcup_{j\geq1}\partial D_j.
\]
The set \(K\) is compact and has empty interior.  The disjointness
of the holes and \eqref{eq:fd-hole-radii} give
\[
  A(K)=\pi-\pi\sum_{j\geq1}r_j^2
  >\frac{15\pi}{16}.
\]
Every circle in \(\Gamma\) is contained in \(K\).
Moreover, \(\Gamma\) is dense in \(K\): if a point of
\(K\cap\mathbb D\) is close to a point in one of the open holes,
the segment joining the two points meets the boundary of that hole
at least as close to the point of \(K\).  The density of the union
of the holes proves the assertion; points of \(\partial\mathbb D\)
already belong to \(\Gamma\).

Let \(|dz|_C\) denote arclength measure on a circle \(C\), and
define
\begin{equation}\label{eq:fd-perimeter-measure}
  \mu=|dz|_{\partial\mathbb D}
       +\sum_{j\geq1}|dz|_{\partial D_j}.
\end{equation}
This is a positive Borel measure of finite mass
\[
  \mu(K)=2\pi\Bigl(1+\sum_{j\geq1}r_j\Bigr)<\infty.
\]
It is atomless, since each summand is atomless.  Its support is
exactly \(K\), since \(\Gamma\) is dense in \(K\) and every
open neighborhood meeting one of its circles has positive arclength
measure on that circle.

Orient all the individual circles counterclockwise.  Define a complex
Borel measure \(\nu\) by
\begin{equation}\label{eq:fd-oriented-measure}
  \int\varphi\,d\nu
  =\int_{\partial\mathbb D}\varphi(z)\,dz
    -\sum_{j\geq1}\int_{\partial D_j}\varphi(z)\,dz
\end{equation}
for bounded Borel measurable functions \(\varphi\).
The series converges absolutely, by the finite total perimeter.
The minus sign gives the inner boundary circles their orientation
as boundaries of the remaining region.  The circles are disjoint,
so \(\nu=g\mu\), where the Borel measurable function \(g\)
is given on those circles by
\[
  g(z)=
  \begin{cases}
    iz,&z\in\partial\mathbb D,\\[2pt]
    -i(z-a_j)/r_j,&z\in\partial D_j,
  \end{cases}
\]
and may be set to zero on \(K\setminus\Gamma\).  Thus
\(|g|=1\) almost everywhere with respect to \(\mu\), and in
particular \(\nu\ne0\).

We claim that
\begin{equation}\label{eq:fd-rational-annihilation}
  \int r\,d\nu=0
  \qquad\bigl(r\in\operatorname{Rat}(K)\bigr).
\end{equation}
A rational function has only finitely many finite poles.  Each of its
poles in \(\mathbb D\) lies in one of the deleted disks, since
there are no poles on \(K\).  Choose \(N\) so that the first
\(N\) holes contain all these poles.  The residue theorem applied
to the unit disk and those \(N\) holes gives
\[
  \int_{\partial\mathbb D}r(z)\,dz
  -\sum_{j=1}^{N}\int_{\partial D_j}r(z)\,dz=0.
\]
For each \(j>N\), the function \(r\) is analytic on a
neighborhood of \(\overline{D_j}\), and its integral around
\(\partial D_j\) is zero by the Cauchy integral theorem.
Furthermore,
\[
  \sum_{j\geq1}
  \left|\int_{\partial D_j}r(z)\,dz\right|
  \leq 2\pi\|r\|_{C(K)}\sum_{j\geq1}r_j<\infty.
\]
This justifies the infinite boundary sum and proves
\eqref{eq:fd-rational-annihilation}.

For every \(1\leq p<\infty\), the functional
\[
  L(f)=\int fg\,d\mu
\]
is bounded on \(L^p(\mu)\): the measure is finite and
\(g\in L^\infty(\mu)\), hence \(g\in L^q(\mu)\) for the
conjugate exponent \(q\), including \(q=\infty\) when
\(p=1\).  It is nonzero, because
\[
  L(\overline g)=\int|g|^2\,d\mu=\mu(K)>0.
\]
By \eqref{eq:fd-rational-annihilation}, it annihilates
\(R^p(K,\mu)\), proving that this closed subspace is proper.
Finally, \(\operatorname{int}K=\varnothing\), so
\eqref{eq:fd-rational-abpe-interior} proves that there are no
analytic bounded point evaluations.
\end{proof}

The transform of this annihilating measure can also be computed
explicitly:
\begin{equation}\label{eq:fd-swiss-transform}
 \CC\nu(z)=2\pi i\,\mathbf1_K(z)
 \qquad\text{for area-almost every }z\in\mathbb C.
\end{equation}
Indeed, the Tonelli theorem and the finite total boundary length
justify summing the absolutely convergent Cauchy integrals at
area-almost every \(z\). The Cauchy integral formula on each circle
then gives
\[
 \CC\nu(z)
 =2\pi i\left(\mathbf1_{\mathbb D}(z)
                 -\sum_j\mathbf1_{D_j}(z)\right)
 =2\pi i\,\mathbf1_K(z)
\]
outside an area-null set, which includes the countable union of
boundary circles. Thus a nonzero Cauchy transform is present in this
example; the missing step is precisely the common-disk analyticity
required by the norming estimate.

\begin{remark}\label{rem:fd-brennan-example}
The boundary-arclength annihilator used above is already recorded by
Brennan \cite[p.~290]{Brennan1971}.  A more carefully chosen Swiss
cheese in \cite[Theorem 2.6]{Brennan1971} has no bounded point
evaluations at all for \(p=2\); the proof occupies pp.~293--294.
The elementary construction above proves the absence of analytic
bounded point evaluations for every finite \(p\), and makes no
claim about the absence of individual bounded point evaluations.
Its measure is the arclength measure \eqref{eq:fd-perimeter-measure},
which is singular with respect to area.  The positive area of \(K\)
does not turn this proof into a counterexample for \(dA|_K\).
\end{remark}

\begin{remark}\label{rem:fd-structure}
In the plane, mean rational approximation in the absence of analytic
bounded point evaluations has by now a far-reaching structure theory.
Conway and Yang \cite{ConwayYang2019} introduced the notion of
non-removable boundary and proved a decomposition theorem for
\(R^p(K,\mu)\) on an arbitrary compact set \(K\), extending Thomson's
decomposition precisely to the situation in which
\(\operatorname{abpe}(R^p(K,\mu))\) may be empty; compact sets with
thin boundaries are treated in \cite{ConwayYang2023}, and boundary
values in \cite{Yang1712}.  The Swiss cheese above thus marks the
point where the fixed-domain method of this paper stops and that
theory begins.
\end{remark}

For this example, every disk centered at a point of \(K\) meets
the deleted open set, hence contains allowed pole locations.  There
is therefore no coordinate disk about any such point on which all
of \(\operatorname{Rat}(K)\) is analytic.  More quantitatively,
the functions \((z-a_j)^{-1}\) have pole distance
\(\operatorname{dist}(a_j,K)=r_j\to0\).  Each one is analytic
on a neighborhood of \(K\), but these neighborhoods have no
common positive width.  This is exactly the distinction used in
\eqref{eq:fd-local-norming}.

\subsection{Finitely many complementary components}

When \(\mathbb C\setminus K\) has only finitely many components,
the Runge approximation theorem gives a precise comparison with a
fixed domain.  It also identifies the evaluation inequalities, not
merely the closed subspaces of \(L^p(\mu)\).

\begin{proposition}\label{prop:fd-finite-complement}
Suppose \(K\subset\mathbb C\) is compact and
\(\mathbb C\setminus K\) has finitely many components.  Choose
one point \(s_j\) in each bounded component, put
\[
  S=\{s_1,\ldots,s_m\},\qquad M=\mathbb C\setminus S,
\]
and let \(\mathcal R_S\) be the rational functions whose finite
poles belong to \(S\).  If \(\mu\) is a finite positive Borel
measure supported on \(K\), then
\begin{equation}\label{eq:fd-finite-closure}
  \overline{\mathcal R_S|_K}^{\,L^p(\mu)}
  =\overline{\mathcal O(M)|_K}^{\,L^p(\mu)}
  =R^p(K,\mu),\qquad 1\leq p<\infty.
\end{equation}
At each point of \(K\), the bounded evaluation inequalities for
these three algebras are equivalent, with the same possible constants.
The same is true for a uniform inequality on any open set
\(U\subset\operatorname{int}K\).  The algebra \(\mathcal O(M)\)
has no bounded point evaluations in \(M\setminus K\).
Consequently its analytic bounded point evaluations coincide with
those of \(R^p(K,\mu)\).
\end{proposition}

\begin{proof}
The finite set \(S\) is disjoint from \(K\), so
\(K\Subset M\).  The set \(S\cup\{\infty\}\) meets every
component of the complement of \(K\) in the Riemann sphere.
The Runge approximation theorem therefore approximates, uniformly
on \(K\), every function analytic on a neighborhood of \(K\)
by functions of \(\mathcal R_S\).  This applies both to every
member of \(\operatorname{Rat}(K)\) and to every member of
\(\mathcal O(M)\).  Since
\[
  \mathcal R_S\subset\operatorname{Rat}(K),\qquad
  \mathcal R_S\subset\mathcal O(M),
\]
their uniform closures on \(K\) coincide.  Uniform convergence
on \(K\) implies \(L^p(\mu)\)-convergence, proving
\eqref{eq:fd-finite-closure}.

To transfer an evaluation inequality from \(\mathcal R_S\) to
either larger algebra at a point \(a\in K\), approximate the
tested function uniformly on \(K\) by functions in
\(\mathcal R_S\) and pass to the limit both at \(a\) and in
\(L^p(\mu)\).  A uniform bound on \(U\subset K\) passes to
the limit in the same way.  The reverse implications follow from
the inclusions above.  Thus this statement uses the actual uniform
approximations on the evaluation set; equality of the completed
\(L^p\)-spaces alone would not identify evaluations at points
outside \(K\).

For completeness, fix \(a\in M\setminus K\).  Removing one
point from a plane domain does not disconnect it.  Hence
\(S\cup\{\infty\}\) still meets every component of the
complement of \(K\cup\{a\}\) in the Riemann sphere.  The
function equal to zero on a neighborhood of \(K\) and equal to
one on a disjoint neighborhood of \(a\) is analytic on a
neighborhood of \(K\cup\{a\}\).  Another application of the
Runge approximation theorem gives \(r_n\in\mathcal R_S\) with
\[
  \sup_K|r_n|\longrightarrow0,
  \qquad r_n(a)\longrightarrow1.
\]
No bounded evaluation inequality can hold at \(a\) for
\(\mathcal O(M)\).  Its analytic bounded evaluations therefore
lie in \(\operatorname{int}K\), where the already established
uniform comparison proves the last assertion.
\end{proof}

The finite-pole comparison illustrates the role of pole distance.
The number \(\operatorname{dist}(K,S)\) is positive, and a closed
coordinate disk compactly contained in \(M\) has positive distance
from all allowed poles in \(S\).  The required analyticity on
that disk is uniform over the whole algebra; no uniform bound on
the coefficients or degrees of its members is needed.  For the
Swiss cheese, choosing one point in each hole cannot give a
fixed domain containing \(K\): any accumulation point of those
chosen points belongs to \(K\), since the holes have disjoint
closures.  The complement of the chosen points is not open at
such an accumulation point, while removing their closure removes
points of \(K\).

More general geometric hypotheses may still allow poles to be
relocated outside a disk about each evaluation point.  Brennan's
Theorem~1 in \cite{Brennan} assumes a positive lower bound for the
diameters of the complementary components.  That argument uses
local pole relocation; it need not provide one globally separated
finite pole set.  The unrestricted rational algebra on the Swiss
cheese has neither the common domain required by the intrinsic
theorem nor that geometric hypothesis.

\section{Measures of non-compact support}\label{sec:real-line}

Compact support entered the preceding sections at three distinct
points. It makes every \(f\in\OO(M)\) bounded on \(\supp\mu\), hence
an element of every \(L^p(\mu)\); it makes the kernel integrable
against a finite measure, by \eqref{eq:area-kernel} and
\eqref{eq:kernel-L1}, and so legitimizes the annihilator identity
\eqref{eq:identity}; and it leaves only finitely many conductor zeros
carrying measure in Section~\ref{sec:affine-transfer}. Dropping it
changes the subject. This section records what is known in that
regime, and we stay throughout on one-dimensional supports, where the
comparison with the preceding results is meaningful: first the real
line, then real algebraic curves in \(\mathbb R^d\). Finite moments replace
compactness as the standing finiteness hypothesis, the polynomial
algebra remains the approximating algebra, and the Thomson-type
dichotomy splits into several inequivalent statements. The material
on curves, and the multivariate picture behind it, is recent work of
Kimsey and the author \cite{KimseyPutinar}.

\subsection{The real line}

The classical Hamburger moment problem, for which \cite{Schmudgen} is
a systematic modern reference, is the model case. Let \(\mu\) be a
positive Borel
measure on \(\mathbb R\), with infinite support, such that
\[
 \int_{\mathbb R}|x|^n\dd\mu(x)<\infty,
 \qquad n=0,1,2,\ldots,
\]
and put \(\PP^p(\mu)=\overline{\C[x]}^{\,L^p(\mu)}\),
\(1\leq p<\infty\). All moments make every polynomial integrable
to every finite power; they do not make every entire function
integrable. Thus the approximation space considered here is explicitly
the closure of the polynomials. The measure is \emph{determinate} if
it is the only positive Borel measure on \(\mathbb R\) with its moment
sequence \(s_n=\int x^n\dd\mu(x)\), and \emph{indeterminate} otherwise.

\paragraph{Moment indeterminacy and analytic evaluations.}
Marcel Riesz proved that indeterminacy is equivalent to bounded
polynomial evaluation at one non-real point: for some
\(a\in\C\setminus\mathbb R\),
\begin{equation}\label{eq:moment-riesz-evaluation}
 |P(a)|\leq C_a\|P\|_{L^2(\mu)}
 \qquad(P\in\C[x]).
\end{equation}
See \cite[Sections 12, 14, and 22, pp.~19--22 and 34]{RieszMomentsIII}.
In fact, bounded evaluation at one such point implies locally uniform
bounds throughout \(\C\). If \((p_n)_{n\geq0}\) are the real
orthonormal polynomials, the indeterminate case is characterized by
local uniform convergence of the reproducing-kernel series
\begin{equation}\label{eq:moment-entire-kernel}
 K_\mu(z,w)=\sum_{n=0}^{\infty}p_n(z)\overline{p_n(w)},
 \qquad z,w\in\C.
\end{equation}
The Cauchy--Schwarz inequality gives
\begin{equation}\label{eq:moment-kernel-bound}
 |P(z)|\leq K_\mu(z,z)^{1/2}\|P\|_{L^2(\mu)}.
\end{equation}
Thus every complex point is an analytic bounded point evaluation for
the polynomial \(L^2\) norm, and the polynomial completion has a
realization as a Hilbert space of entire functions. These conclusions
already appear in Riesz's discussion of the orthogonal expansions;
see \cite[pp.~39 and 52]{RieszMomentsIII},
\cite[Sections 13--14, pp.~219--220]{RieszParseval1923}, and
\cite[p.~101]{BergChristensen}. Since the polynomial \(L^2\) norm
depends only on the moments, these evaluation inequalities and their
kernel are the same for every representing measure of the moment
sequence.

\paragraph{Density and the representing measure.}
Riesz's completeness theorem says that polynomials are dense in
\(L^2(\mu)\) if \(\mu\) is determinate; within an indeterminate
moment class, they are dense precisely for the \emph{Nevanlinna
extremal}, or \emph{N-extremal}, representing measures
\cite[Sections 15--16, pp.~220--223]{RieszParseval1923}.
These correspond to constant real parameters, together with the
parameter \(\infty\), in the Nevanlinna parametrization; see
\cite[pp.~101--102 and 105]{BergChristensen}.
An indeterminate N-extremal measure is discrete, with support having
no finite accumulation point. It therefore gives the decisive
contrast: \(\PP^2(\mu)=L^2(\mu)\), while analytic bounded point
evaluations exist on all of \(\C\).
Restriction of the entire-function realization to this discrete support
represents every element of \(L^2(\mu)\). Evaluations away from the
support refer to that analytic realization of the polynomial completion.
Consequently, although analytic evaluations depend only on the moment
sequence, density in the ambient \(L^2\) space distinguishes its
representing measures.

\paragraph{The exponent and the role of multiplication.}
Berg and Christensen prove
\cite[Theorem 2, p.~106]{BergChristensen} that for every indeterminate
measure
\begin{equation}\label{eq:moment-bc-nondensity}
 \PP^p(\mu)\ne L^p(\mu),\qquad 2<p<\infty.
\end{equation}
Their short annihilator argument also locates the obstruction to
extending the compact-support reasoning. Fix \(z\notin\mathbb R\)
and write \(g_z(x)=K_\mu(z,x)\). The reproducing identity gives
\[
 g_z\in L^2(\mu),\qquad
 P(z)=\int_{\mathbb R}P(x)g_z(x)\dd\mu(x),
\]
and hence \(G_z(x)=(x-z)g_z(x)\) satisfies
\begin{equation}\label{eq:moment-annihilator}
 \int_{\mathbb R}P(x)G_z(x)\dd\mu(x)
 =(xP)(z)-zP(z)=0,
 \qquad P\in\C[x].
\end{equation}
This function is nonzero, since \(\int g_z\dd\mu=1\) and
\(x-z\ne0\) on \(\mathbb R\). For \(1\leq q<2\), the
H\"older inequality and the moment assumptions imply
\[
 \|G_z\|_{L^q(\mu)}
 \leq \|g_z\|_{L^2(\mu)}
 \left(\int_{\mathbb R}|x-z|^{2q/(2-q)}\dd\mu(x)
 \right)^{(2-q)/(2q)}<\infty.
\]
Taking \(q=p/(p-1)\) proves \eqref{eq:moment-bc-nondensity}.
If the support were compact, multiplication by \(x-z\) would
preserve \(L^2(\mu)\), and the same nonzero annihilator would
exclude \(L^2\) density. On an unbounded support this step fails:
for an indeterminate N-extremal measure, necessarily
\(G_z\notin L^2(\mu)\).

The remaining density results show that the exponent \(2\) is a
real threshold. Berg and Christensen exhibit indeterminate measures
for which polynomials are dense for every \(1\leq p<2\), but not
for \(p=2\) \cite[Theorem 4, pp.~108--109]{BergChristensen}.
Determinacy always gives density for \(1\leq p\leq2\), but need
not give density for any larger exponent: removing the entire mass
of one atom from an indeterminate N-extremal measure produces a
determinate measure with polynomial nondensity for every \(p>2\)
\cite[Theorem 7, pp.~111--112]{BergChristensen}.
On the other hand, the stronger tail condition
\(\int e^{a|x|}\dd\mu(x)<\infty\) for some \(a>0\) ensures
density for every finite \(p\geq1\)
\cite[Theorem 6, pp.~110--111]{BergChristensen}.

The distinction can also be expressed by Riesz's weighted criterion
\cite[Section 16, p.~223]{RieszParseval1923}:
\begin{equation}\label{eq:moment-weighted-criterion}
 \mu\text{ is determinate}
 \quad\Longleftrightarrow\quad
 \overline{\C[x]}^{\,L^2((1+x^2)\mu)}
 =L^2((1+x^2)\mu).
\end{equation}
The weighted norm is the graph norm of the multiplication operator
\(M_xf=xf\) on \(L^2(\mu)\). Thus determinacy requires
polynomial approximation in this graph norm, a stronger condition
than ordinary \(L^2\) density when the support is unbounded.
For a compactly supported measure on \(\mathbb R\), these norms
are equivalent, and the Weierstrass approximation theorem gives
polynomial density in every finite \(L^p\). For unbounded support,
non-real analytic bounded point evaluations in the polynomial
\(L^2\) norm detect moment indeterminacy, while density also
depends on the representing measure and on the exponent.

\subsection{Real algebraic curves}

Let \(X\subset\mathbb R^d\) be a real affine algebraic curve admitting
a proper polynomial parameterization
\[
 u:\mathbb R\longrightarrow X,
\]
that is, a map with real polynomial components whose image omits at
most finitely many points of \(X\) and which is injective off a finite
set; such an \(X\) is called a real polynomial curve, and
\cite{SendraWinklerPerezDiaz} is a systematic reference for these
parameterizations. The complexification \(X_{\mathbb C}\), defined by
the complexified ideal, carries the extension
\(U:\C\longrightarrow X_{\mathbb C}\), again proper with finite
fibers, and \(U^*\) identifies the fields of rational functions. A
positive Borel measure on \(X\) is admissible when it integrates every
polynomial function; it has analytic bounded point evaluations on
\(X_{\mathbb C}\) when
\[
 |p(\lambda)|\leq C\norm{p}_{L^2(\mu)},
 \qquad \lambda\in V,\quad p\in\C[X_{\mathbb C}],
\]
for some nonempty open \(V\subset X_{\mathbb C}\) and some finite
\(C\). This is Definition~\ref{def:evaluation} with the polynomial
algebra of the complexified curve in place of \(\OO(M)\).

\begin{theorem}[Kimsey--Putinar {\cite[Theorem 4.4]{KimseyPutinar}}]
\label{thm:kp-curve}
Let \(X\subset\mathbb R^d\) be a real polynomial curve and let \(\mu\)
be an admissible positive measure supported on \(X\). Then \(\mu\) is
\(X\)-indeterminate if and only if \(\mu\) admits analytic bounded
point evaluations on \(X_{\mathbb C}\).
\end{theorem}

For \(X=\mathbb R\) this is Riesz's criterion
\eqref{eq:moment-riesz-evaluation}. The passage to a curve rests on a
multiplier that a reader of Section~\ref{sec:affine-transfer} will
recognize. Let \(F\subset X_{\mathbb C}\) be the ramification locus of
the parameterization, let \(G=U^{-1}(F)\), and let
\(w\in\mathbb R[t]\) have simple zeros exactly on \(G\); then
\(w=U^*\omega\) for some \(\omega\in\mathbb R[X]\), and every
\(h\in\mathbb R[t]\) descends to \(X\) after multiplication by
\(w^2\). Thus \(\omega\) is a conductor for the parameterization,
exactly as \(\kappa\) is a conductor for the normalization in
Lemma~\ref{lem:stein-conductor}, and indeterminateness is transferred
between the line and the curve by multiplying with it, as density was
transferred in Proposition~\ref{prop:conductor-density}. The
substitute for the truncation step \eqref{eq:conductor-range} is the
fact that a nonnegative polynomial weight with finitely many zeros
preserves indeterminateness \cite[Lemma 4.3]{KimseyPutinar}, and the
finite codimension of the ideal of \(G\) is absorbed on the
Bergman-space side of the evaluation inequality, as the finitely many
atoms were absorbed by interpolation in
Proposition~\ref{prop:conductor-density}.

Beyond polynomial curves, one implication survives under a real
algebraic hypothesis. Call \(X\) a Plaumann--Scheiderer curve if every
polynomial function nonnegative on \(X\) is a sum of squares in
\(\mathbb R[X]\); such curves were studied in detail by Scheiderer
\cite{Scheiderer2003} and Plaumann \cite{Plaumann2010}. On one of
them, an admissible measure admitting analytic bounded point
evaluations on \(X_{\mathbb C}\) is indeterminate
\cite[Theorem 4.5]{KimseyPutinar}: the sum-of-squares certificate
replaces the parameterization, and \(\|x-\beta\|^{-2}\) is a
separating function for a weighted measure at an evaluation point
\(\beta\).

\subsection{Departures from the Thomson-type dichotomy}

Theorem~\ref{thm:stein-dichotomy} and Theorem~\ref{thm:kp-curve} are
both dichotomies on a one-dimensional support, both with analytic
bounded point evaluations on one side. Their other sides are
different, and the difference is not an artifact of the formulations.

\paragraph{Non-density is no longer the right invariant.}
On the line, with all moments finite,
\[
 \PP^2(\mu)\neq L^2(\mu)
 \ \Longrightarrow\ \mu\ \text{is indeterminate}
 \ \Longleftrightarrow\ \mu\ \text{has analytic bounded point
 evaluations},
\]
the implication by Riesz's completeness theorem and the equivalence by
\eqref{eq:moment-riesz-evaluation}. Neither arrow can be reversed, and
the two failures are of different natures. An indeterminate
N-extremal measure has \(\PP^2(\mu)=L^2(\mu)\) while every point of
\(\C\) is an analytic bounded point evaluation, so the converse of the
implication fails inside a single indeterminate moment class. For
\(p>2\) the implication itself fails: removing the mass of one atom
from an indeterminate N-extremal measure produces a determinate
measure, hence one without analytic bounded point evaluations, for
which \(\PP^p(\mu)\neq L^p(\mu)\)
\cite[Theorem 7]{BergChristensen}. Under compact support no such
separation is possible, since Theorem~\ref{thm:main} makes
non-density, simultaneously for every exponent, equivalent to the
existence of analytic evaluations.

\paragraph{The evaluation set is as large as possible.}
Under compact support the analytic bounded point evaluations lie in
the hull \(\widehat K\) of Remark~\ref{rem:hull}, and
Theorem~\ref{thm:main} produces one coordinate disk. For an
indeterminate measure on the line they fill the whole plane, by
\eqref{eq:moment-kernel-bound}, and on a real polynomial curve they
fill the complexification \(X_{\mathbb C}\). The completion is then a space of entire
functions, and the evaluations are determined by the moment sequence
alone, hence shared by every representing measure of the class, while
density is not.

\paragraph{Finite maps need not transfer the dichotomy.}
Under compact support the normalization, a finite proper map,
preserves density by Proposition~\ref{prop:conductor-density} and
transfers analytic evaluations exactly by
Proposition~\ref{prop:exact-abpe-transfer}. For moments this fails:
on the parabola \(x=y^2\) there is an admissible measure,
indeterminate on the curve, whose push-forward under the projection to
the \(x\)-axis, a finite morphism, is determinate on the line
\cite[Section 4.3]{KimseyPutinar}. The mechanism is the sensitivity of
indeterminateness to the prescribed support, visible already in the
contrast between the Hamburger and the Stieltjes problems
\cite{BergThill}: a finite morphism changes the support, and with it
the class of competing measures.

\paragraph{Some curves carry no indeterminate measure at all.}
The rational curve \(\Gamma=\{(x,y):y(1+x^2)=1\}\), the image of
\(t\mapsto(t,(1+t^2)^{-1})\), supports no indeterminate admissible
measure whatsoever, because the bounded polynomial functions on
\(\Gamma\) separate its points \cite{PutinarVasilescu}. Its
parameterization is rational but not polynomial, so
Theorem~\ref{thm:kp-curve} does not apply, and the hypothesis of a
polynomial parameterization there is not a technicality. Nothing of
the kind happens under compact support: on every open Riemann surface,
and on every reduced Stein curve, measures with proper closure are
abundant, area measure on a coordinate disk being one.

\paragraph{The mechanism is variational, not capacitary.}
The planar estimates of Section~\ref{sec:planar} rest on the Cauchy
transform of a finite compactly supported annihilating measure and on
analytic capacity, and neither survives the passage to an unbounded
support. The substitute is Riesz's variational principle: a measure is
indeterminate precisely when some continuous non-polynomial function
\(\varphi\) of polynomial growth is separating, in the sense that
\[
 \sup_{p\leq\varphi}\int p\dd\mu
 \;<\;\inf_{q\geq\varphi}\int q\dd\mu,
\]
the bounds running over polynomials
\cite[Theorem 1.1]{KimseyPutinar}. On the line every non-polynomial
function of polynomial growth is separating, a corollary of Riesz's
study of the Christoffel function \cite[Remark 1.3]{KimseyPutinar};
in several variables this already fails, and the identification of
universal separating functions, among them
\(\cos(\langle x,\xi\rangle+\epsilon)\) from the Fourier transform,
\((\langle a,x\rangle+1)^{-1}\) from the Fantappi\`e transform on a
convex cone, the indicators of orthants from the distribution
function, and the Poisson kernel, becomes a subject in itself
\cite[Sections 2 and 3]{KimseyPutinar}. The monotone polynomial
approximation of such kernels, from below and from above, is the
analogue here of the norming inequality \eqref{eq:half-disk}.

\paragraph{Quantitative gauges and reconstruction from moments.}
Non-density was detected in Section~\ref{sec:intrinsic} by a nonzero
Cauchy transform of an annihilating measure, with analytic capacity
controlling the exceptional set. Indeterminateness is detected instead
by the non-vanishing of the Christoffel function
\(\rho(\alpha)=\inf\{\int|p|^2\dd\mu:p(\alpha)=1\}\), or by the
Poisson-kernel gauge
\[
 \kappa_\mu(x,t)=\inf\left\{\int(q-p)\dd\mu:
 p\leq P(x-\cdot\,,t)\leq q\right\},
\]
again with polynomial \(p,q\): its positivity at a single point of the
half-space certifies indeterminateness, it measures the length of the
interval of values \(P_\nu(x,t)\) taken over all measures \(\nu\)
moment-equivalent to \(\mu\), and its zero set is a proper real
analytic subset \cite[Theorem 3.1, Lemma 3.2, and
Proposition 3.3]{KimseyPutinar}. This is where the comparison bears on
reconstruction. The power moments of a measure of non-compact support
are incomplete data, whereas the Fourier--Laplace, Fantappi\`e and
Poisson transforms are complete and effectively invertible; the gauges
above measure the gap between the two, and the Christoffel--Darboux
kernel attached to the moment data \cite{LasserrePauwelsPutinar} is
the computational vehicle on this side, as the Cauchy transform is on
the compact side. These phenomena motivate the non-compact-support
problems stated in the closing section.

\section*{Concluding remarks and open problems}
\addcontentsline{toc}{section}{Concluding remarks and open problems}

The main results of this paper are existence statements.  The
following natural questions remain open.

\begin{enumerate}
\item \emph{Decomposition.}  Beyond existence, Thomson's theorem
provides a decomposition of \(P^p(\mu)\) into a full \(L^p\) summand
and irreducible summands carrying analytic bounded point evaluations
\cite{Thomson}, and Conway and Yang extended that decomposition to
\(R^p(K,\mu)\) through non-removable boundaries \cite{ConwayYang2019}.
Whether \(\AP^p(M,\mu)\) on an open Riemann surface, or
\(\AP^p(X,\mu)\) on a reduced Stein curve, admits an analogous
decomposition is plausible, but open.
\item \emph{Fine boundary behavior.}  On the evaluation disks produced
by Theorem~\ref{thm:main}, the nontangential limits and the index
results for invariant subspaces of Aleman--Richter--Sundberg
\cite{ARS}, and the boundary-value theory of \cite{Yang1712}, have no
surface analogue yet.
\item \emph{Non-compact support.}  Section~\ref{sec:real-line} shows
that, on one-dimensional supports and for measures with all moments,
the dichotomy of Theorem~\ref{thm:main} is replaced by the equivalence
between moment indeterminateness and the existence of analytic bounded
point evaluations, proved by Riesz on the line and carried to real
polynomial curves in Theorem~\ref{thm:kp-curve}.  Two questions
suggest themselves.  Is there an analogue for a real one-dimensional
support that admits no polynomial parameterization, such as the real
locus of a curve of positive genus, or of a transcendental curve like
\(X_{\sin}\) of Section~\ref{subsec:sine-curve}?  And is there a
framework, on an open Riemann surface, in which a measure of
non-compact support subject to integrability hypotheses weaker than
compactness still obeys a Thomson-type theorem, with the conclusion
weakened as Section~\ref{sec:real-line} shows it must be?
\item \emph{Rational-type algebras.}  For algebras of functions
analytic only on varying neighborhoods of the support, the surface
analogue of \(\operatorname{Rat}(K)\),
Section~\ref{sec:fixed-domain} shows that the dichotomy fails as
stated.  Transplanting the non-removable boundary framework of
\cite{ConwayYang2019} to Riemann surfaces is an open problem.
\end{enumerate}

\section*{Acknowledgment}

During the development of this work, the author used ChatGPT~6
(OpenAI) and Claude Fable~5 (Anthropic) as interactive aids.  The
author specified the questions, hypotheses, and estimates required in
these exchanges, and used the suggestions as material for further
mathematical development.  The author determined the final statements
and conclusions and takes full responsibility for all content.

\end{document}